\documentclass[11pt,reqno]{amsart}
\usepackage[letterpaper,hmargin=1.12in,vmargin=1.02in,headheight=15pt]{geometry}
\usepackage{amsmath,amssymb,lmodern,microtype,xcolor}
\usepackage{tikz}
\definecolor{links}{HTML}{005C64}
\usepackage[unicode,colorlinks=true,allcolors=links,
  pdftitle={The Erdős similarity conjecture for uncountable sets},
  pdfauthor={Alexia Yavicoli}]{hyperref}
\newtheorem{theorem}{Theorem}[section]
\newtheorem{lemma}[theorem]{Lemma}
\newtheorem{corollary}[theorem]{Corollary}
\newtheorem{proposition}[theorem]{Proposition}
\newtheorem*{recalledtheorem}{Theorem~\ref{\recalledlabel}}
\newcommand{\statementformula}[2]{%
  \begin{equation}\label{#1}#2\end{equation}}
\newcommand{\recalledformula}[2]{%
  \begin{equation*}\tag{\ref*{#1}}#2\end{equation*}}
\newcommand{\recalltheorem}[3][]{%
  \par\addvspace{\medskipamount}%
  \vbox{%
    \def\recalledlabel{#2}%
    \let\statementformula\recalledformula
    \noindent We recall the statement of Theorem~\ref{#2}.\par
    \begin{recalledtheorem}[#1]
      #3%
    \end{recalledtheorem}%
  }\par\nobreak}
\theoremstyle{remark}

\newtheorem*{remark*}{Remark}
\newcommand{\R}{\mathbb R}
\newcommand{\N}{\mathbb N}
\newcommand{\Q}{\mathbb Q}
\newcommand{\Z}{\mathbb Z}
\newcommand{\T}{\mathbb T}
\newcommand{\F}{\mathcal F}
\newcommand{\A}{\mathcal A}
\newcommand{\tree}{\{0,1\}}
\newcommand{\arx}[1]{\mbox{\href{https://arxiv.org/abs/#1}{arXiv:#1}}}
\DeclareMathOperator{\diam}{diam}
\newcommand{\keepstatement}[1]{%
  \AddToHook{env/#1/before}{\par\addvspace{\medskipamount}\vbox\bgroup}%
  \AddToHook{env/#1/after}{\egroup\par\addvspace{\medskipamount}}}
\keepstatement{theorem}
\keepstatement{lemma}
\keepstatement{proposition}
\keepstatement{corollary}

\title[Erd\H{o}s similarity for uncountable sets]
{The Erd\H{o}s similarity conjecture for uncountable sets}

\author{Alexia Yavicoli}
\address{Department of Mathematics, University of British Columbia, Vancouver, BC V6T 1Z2, Canada}
\email{yavicoli@math.ubc.ca}

\thanks{A.~Y. was supported in part by the Natural Sciences and Engineering Research
Council of Canada (NSERC), grants GR030571 and GR030540.}



\begin{document}
\begin{abstract}
We prove the Erd\H{o}s similarity conjecture for every uncountable
subset of the real line. Given such a set $A$ and $\varepsilon>0$,
we construct a compact set $E\subset[0,1]$ of Lebesgue measure
greater than $1-\varepsilon$ containing no affine copy of $A$.
In fact, we can choose $E$ to contain no image $f(A)$ with $f$
nonconstant and real analytic on an open interval containing $A$.

If $A$ is uncountable and analytic, we obtain a set of full
measure in $\R$ containing none of these images and no uncountable
image of $A$ under a convex or concave function on an interval
containing $A$. In particular, we find a null set $B$ such that
$A+\lambda B=\R$ for every $\lambda\ne0$. For nonempty perfect
sets this answers a question of Jung and Lai.
\end{abstract}
\maketitle

\section{Introduction}

An affine copy of a set $A \subset \R$ is a set $u+tA$, where
$u \in \R$ and $t \in \R \setminus \{0\}$. We say that $A$ is
\emph{measure universal} if every measurable set of positive
Lebesgue measure contains an affine copy of $A$.
Erd\H{o}s \cite[Problem~4.33.7]{E} conjectured that no infinite
set is measure universal.

We prove the conjecture for \emph{every uncountable set}
$A \subset \R$. We make no measurability assumption on $A$.
For every $\varepsilon > 0$ we find a compact set $E \subset [0,1]$
of measure greater than $1-\varepsilon$ such that
\[
             u+tA\not\subset E
       \qquad\text{for all }u \in \R\text{ and }t \in \R \setminus \{0\}.
\]

Can we find a set of \emph{full} measure in $\R$ containing no
affine copy of $A$? We say that $A$ is \emph{full measure universal}
if every set of full measure contains an affine copy of $A$.
Every countable set $A$ has this property. Indeed, if $G$ has
full measure, so does $\bigcap_{a \in A}(G-a)$, and for each $u$
in this intersection we have $u+A \subset G$.

We prove that for analytic sets the converse holds. Given an
uncountable analytic set $A \subset \R$, we construct a set of full
measure containing no affine copy of $A$. Let us first explain how
this stronger conclusion is related to a question of Jung and Lai.

Let $K \subset \R$ be a nonempty perfect set. Erd\H{o}s, Kunen
and Mauldin \cite[Theorem~1]{EKM} proved that there exists a
perfect set $B_0$ of measure zero such that $K+B_0 = \R$. What
if we also ask that $K+2B_0 = \R$? We can enlarge $B_0$, taking
$B = B_0 \cup \frac12 B_0$. Then $B_0 \subseteq B$ and $B_0 \subseteq 2B$,
so both $K+B$ and $K+2B$ are equal to $\R$. In the same way,
given a countable set $\Lambda \subset \R \setminus \{0\}$, take
\[
             B = \bigcup_{\lambda \in \Lambda}\lambda^{-1}B_0.
\]
Then $|B| = 0$ and $K+\lambda B = \R$ for all $\lambda \in \Lambda$.

Jung and Lai \cite[Conjecture~4.8]{JL} asked whether we can take
$\Lambda = \R \setminus \{0\}$. See also \cite[Conjecture~3.4]{JLM}.
The above union no longer works. A single $b \in B_0$
different from zero would give us all the nonzero real numbers
$b/\lambda$. We give an affirmative answer for every nonempty
perfect set and, more generally, for every uncountable analytic set.

Let us see what this has to do with the Erd\H{o}s similarity
conjecture. Fix $u \in \R$ and $t \ne 0$. For $k \in K$ and $b \in B$
we have
\[
             u+tk = -b\quad \Longleftrightarrow \quad
                     -\frac ut = k+\frac1t b.
\]
Thus, if $K+(1/t)B = \R$, then $-B$ intersects $u+tK$ for every
$u \in \R$. If $B$ has measure zero and this holds for every
$t \ne 0$, the set $\R \setminus (-B)$ has full measure and contains
no affine copy of $K$. Conversely, suppose that $E$ has full
measure and contains no affine copy of $K$. Take
$B = -(\R \setminus E)$. Given $y \in \R$ and $\lambda \ne 0$, apply
the assumption to the copy $(K-y)/\lambda$. Some $k \in K$ satisfies
$(k-y)/\lambda = -b$ for a $b \in B$, i.e., $y = k+\lambda b$.

A set is \emph{perfect} if it is closed and has no isolated points.
A Cantor set in $\R$ is a nonempty compact perfect set containing no
interval of positive length. Equivalently, it is homeomorphic to the
space $\tree^{\N}$ of infinite binary sequences with the product
topology. We use this last definition in an arbitrary metric space.
We write $A+B = \{a+b:a \in A,\ b \in B\}$ and use $|E|$ for Lebesgue
measure. An $F_\sigma$ set is a countable union of closed sets, and a
$G_\delta$ set is a countable intersection of open sets.

By an \emph{analytic set} we mean a continuous image of a complete
separable metric space. In particular, every Borel subset of
$\R^d$ is analytic.
We will use Souslin's perfect set theorem for analytic sets
\cite[Theorem~29.1]{Kechris}. It says that every uncountable
analytic subset of a complete separable metric space contains a
Cantor set. We will often apply this result to
$A \cap U$, where $U$ is open. To see that $A \cap U$ is analytic,
write $U$ as a countable union of closed sets and take their
preimages under a continuous map onto $A$. The disjoint union of
these closed subspaces is again completely metrizable and separable,
and maps continuously onto $A \cap U$.

A function $f\colon J \to \R$ on an open interval $J$ is
\emph{real analytic} if for every $p \in J$ there are $r > 0$ and
real numbers $a_0,a_1,\ldots$ such that $(p-r,p+r) \subset J$ and
\[
       f(x) = \sum_{j = 0}^\infty a_j(x-p)^j
          \qquad\text{for all }x \in (p-r,p+r).
\]

\newcommand{\mainstatement}{%
Let $A\subset\R$ be uncountable and analytic. There is a null
$F_\sigma$ set $B\subset\R$ with the following properties.

If $f$ is a nonconstant real analytic function on an open interval
containing $A$, then for every $y\in\R$ there is a Cantor set
$T\subset A$ such that
\statementformula{eq:representations}{
                y-f(T)\subset B,
                \qquad f|_T\text{ is continuous and injective}.
}
In particular, $f(A)+B=\R$.

For every real-valued convex or concave function $f$ on an interval
containing $A$,
\statementformula{eq:sharp}{
             f(A)+B=\R\quad\Longleftrightarrow\quad
                         f(A)\text{ is uncountable}.
}
Whenever $f(A)$ is uncountable, the Cantor-set conclusion
\eqref{eq:representations} also holds for every $y\in\R$.
Consequently,
\statementformula{eq:polynomial}{
                  P(A)+B=\R
       \quad\text{for every nonconstant real polynomial }P,
}
and
\statementformula{eq:scales}{
                   A+\lambda B=\R\qquad\text{for all }\lambda\ne0.
}
}

\begin{theorem}\label{thm:main}
\mainstatement
\end{theorem}

Fix $y \in \R$. How many $b \in B$ can we use in the representation
$y = f(x)+b$ with $x \in A$? For a given $x$ the only possible
choice is $b = y-f(x)$. By \eqref{eq:representations}, every $x \in T$
gives such a $b$, and different points of $T$ give different
values of $b$. In fact, $y-f(T)$ is a Cantor set. The continuous
bijection $x \mapsto y-f(x)$ from $T$ onto $y-f(T)$ has continuous
inverse, since the image of every closed subset of $T$ is compact
and hence closed. In particular, there are as many choices for
$b$ as there are real numbers.

Put $C = -B$. As for affine copies, we have
\[
       y \in f(A)+B \quad \Longleftrightarrow \quad
                     (f(A)-y) \cap C \ne \varnothing .
\]
For $y = 0$ we obtain that $C$ intersects every affine copy of $A$.
Moreover, $f(T) \subset C \cap f(A)$, so this intersection contains
a Cantor set for every nonconstant real analytic $f$ in the theorem
and for every convex or concave $f$ for which $f(A)$ is uncountable.
Hence $\R \setminus C$ is a dense $G_\delta$ set of full measure
containing none of these images. Together with the observation
about translates of countable sets this characterizes the analytic
sets which are full measure universal. In Corollary~\ref{cor:analytic}
we also give a necessary condition for an arbitrary set to be full
measure universal.

\subsection*{The Erd\H{o}s similarity conjecture for all uncountable sets}
Let $A \subset \R$ be uncountable. We can always apply
Theorem~\ref{thm:main} to $\overline A$, since it is closed and
uncountable. This gives a set $G$ of full measure containing no
affine copy of $\overline A$. Why does this suffice to prove
the Erd\H{o}s similarity conjecture for $A$?

If $G$ contains $u+tA$, we only know that $\overline G$ contains
$u+t\overline A$, and $\overline G = \R$. For the usual conjecture
we are free to pass to a compact subset of $G$ of
positive measure. In fact, given $\varepsilon > 0$, by inner
regularity we can take a compact set $E \subset G \cap [0,1]$ with
$|E| > 1-\varepsilon$. Now, for $u \in \R$ and $t \ne 0$,
\[
 u+tA \subset E\quad \Longrightarrow \quad
 u+t\overline A = \overline{u+tA} \subset E \subset G,
\]
a contradiction.

There is a small point to take into account if we want to avoid
all nonconstant real analytic images of $A$ with the same $E$.
For example, if $A = (0,1)$ and $f(x) = 1/x$, $f$ is not defined
at $0 \in \overline A$. Which points of $\overline A$ can we always use?
Every open interval containing $A$ contains
\[
          A_0 = \overline A \cap \operatorname{int}(\operatorname{conv} A).
\]
At most the two endpoints of the convex hull have been discarded,
so $A_0$ is an uncountable Borel set. Apply Theorem~\ref{thm:main}
to $A_0$ and take a compact subset $E$ of $[0,1]$ as above,
of measure greater than $1-\varepsilon$, containing none of
the images $f(A_0)$. For each $x \in A_0$ we can take $a_j \in A$
tending to $x$. If $f(A) \subset E$, then $f(x) = \lim_j f(a_j) \in E$,
since $E$ is closed. This gives $f(A_0) \subset E$, a contradiction.
In Corollary~\ref{cor:periodic} we obtain a closed $1$-periodic
set avoiding all these images, of measure at least $1-\varepsilon$
in every interval of length one.

\subsection*{Relation to earlier work}
Taking $P(x) = x/\lambda$ in \eqref{eq:polynomial} and
multiplying by $\lambda$ gives \eqref{eq:scales}. This answers
the question of Jung and Lai for every nonempty perfect set
$K \subset \R$, since $K$ is closed and uncountable. In particular
no Cantor set is measure universal, as conjectured in
\cite[Conjecture~3.1]{JLM}.

What if we ask for a dense $G_\delta$ set containing no affine
copy of a given Cantor set $K \subset \R^d$? Gallagher, Lai and
Weber \cite[Theorem~1.4]{GLW} proved that such a set exists.
Jung and Lai \cite{JLthin} showed that one can even avoid all
the images $g(K)$ for $g$ a $C^1$ local diffeomorphism of
$\R^d$. A dense $G_\delta$ set can have measure zero. Can one
take it to have full measure and still avoid all these images?
See the discussion following the proof of Theorem~8.1 in the
preprint of Jung and Lai.

For affine copies on the line Gallagher, Lai and Weber
\cite[Theorem~1.5]{GLW} were able to take a single dense
$G_\delta$ set of full measure containing no affine copy of \emph{any} Cantor
set of positive Newhouse thickness. If we fix $K$ we can drop the
assumption on thickness. Indeed, in Corollary~\ref{cor:hd}
we answer their Conjecture~1.8 in every dimension. For each
Cantor set $K \subset \R^d$ we find a dense $G_\delta$ set of
full measure containing no image of $K$ by an invertible
affine map.

Let us go back to the line. In joint work with Shmerkin
\cite[Corollary~1.5]{SY} we proved that, given a Cantor set
$K \subset \R$, there is a null set $B$ such that
\[
    |\,\R \setminus (f(K)+B)\,| = 0
    \quad\text{for every bi-Lipschitz } f\colon \R \to \R.
\]
The same $B$ works for every $f$. The exceptional set
$N_f = \R \setminus (f(K)+B)$, however, may depend on $f$.
Indeed, $N_{f+c} = N_f+c$ for all $c \in \R$. If $y \in N_f$,
then $0 \in N_{f-y}$, so $(f(K)-y) \cap (-B) = \varnothing$.
Thus to ensure that $-B$ intersects every image in this
family we need $f(K)+B = \R$ for every $f$ in the family.

Maxmud and Suomala \cite[Corollary~1.4]{MS}
used percolation on trees to obtain a null set intersecting $u+tK$
for almost every $(u,t)$.

For polynomials, in \cite[Corollary~3.9]{SY} we proved
\eqref{eq:polynomial} for Borel sets $A \subset [0,1]$ of logarithmic
Hausdorff dimension greater than $1$ or logarithmic packing dimension
greater than $2$. In defining these dimensions one replaces $r^s$
by $(\log\frac1r)^{-s}$ for $r$ small. Here we need no assumption
on the dimension of $A$.

Let us explain where we used the dimension assumptions. In
order to obtain an interval in each $f(A)+B$ we needed many
$\delta$-separated points in small pieces of $A$. Even for a
single $f$ the argument in \cite[Theorem~3.8]{SY} required the
number of these points divided by $\log(1/\delta)$ to be
arbitrarily large as $\delta\downarrow0$. For a family of
functions we had to take into account also the number of balls
of radius $\delta$ needed to cover it in the uniform norm.
In Section~\ref{sec:examples} we give a Cantor set $K$ which
can be covered by $o(\log(1/\delta))$ intervals of radius
$\delta$. Even in the whole of $K$ we cannot find the required
number of points. Indeed, an interval of radius $\delta$ contains
at most three points at mutual distances at least $\delta$.

Here we can start with \emph{any two} points $a < b$ of $K$.
For example, suppose we want a set $H$ of small measure
intersecting all the copies $u+tK$ with $|u| \le 1$ and
$1 \le t \le 3/2$. Whatever $a,b$ we choose,
\[
              \frac{(u+tb)-(u+ta)}{b-a} = t .
\]
Take two small disjoint pieces of $K$ about $a$ and $b$,
respectively. In each choose two more points and repeat. We
obtain a binary tree with $K$ at the root. Before we are given
$u$ and $t$ we fix the tree and choose a point in each piece of
the last generation. For each $u,t$ we then follow a path to
one of these points $x$ with $u+tx \in H$. The distances between
the points in a pair may change at every step. In units of
each such distance their images are always $t$ apart, and the
bound in Lemma~\ref{lem:finite} depends on the depth of the
tree and on none of these distances.

To pass from sets of arbitrarily small measure to a null
set we adapt the recursive rectangles construction of Shmerkin
and Yavicoli \cite[Section~3.1]{SY}, inspired by work of
Erd\H{o}s, Kunen and Mauldin \cite{EKM}
and of Talagrand \cite{Talagrand}.

What can we say about a countably infinite set $A$? Every set of
full measure contains a translate of $A$. Can we find a set of
positive measure containing no affine copy of $A$? In joint work
with Mooroogen \cite[Theorems~3.3 and~4.8]{MY} we give a sufficient
condition in terms of the images of finite subsets of $A$ on tori.
For instance, we construct two sets $U,V \subset \R$, each consisting
of a sequence converging to zero together with its limit, such that
neither $U+V$ nor $U-V$ is measure universal.
For a strictly decreasing sequence of positive numbers tending to
zero, Burgin, Gao and Yip \cite[Theorem~1.3]{BY} give a condition
on the relative gaps of finite subsets of the sequence under which
there are compact subsets of $[0,1]$ of measure arbitrarily close to
one containing no image of any tail under a nonconstant polynomial.
Under a stronger condition the same holds for functions real analytic
and nonconstant near zero, for every tail on which they are defined.

\subsection*{Smooth images}
How much regularity do we need in the first part of
Theorem~\ref{thm:main}? Observe that if $f$ is nonconstant and real
analytic on an open interval $J$, the zeros of $f'$ are isolated.
Hence, if $A \subset J$ is uncountable, so is
$\{x \in A:f'(x) \ne 0\}$. With this last assumption we can replace
real analyticity by a local H\"older condition on the derivative.

Recall that, given $0 < \alpha \le 1$, we write
$f \in C^{1,\alpha}_{\mathrm{loc}}(J)$ if $f \in C^1(J)$ and for
each compact interval $I \subset J$ there exists $M_I$ such that
\[
       |f'(x)-f'(z)| \le M_I |x-z|^\alpha\qquad\text{for all }x,z \in I.
\]

\newcommand{\smoothstatement}{%
Let $A\subset\R$ be uncountable and analytic. There is a null
$F_\sigma$ set $C\subset\R$ such that, whenever $f$ belongs to
$C^{1,\alpha}_{\mathrm{loc}}(J)$ for some $0<\alpha\le1$ and some
open interval $J\supset A$, and
$$\{x\in A:f'(x)\ne0\}\text{ is uncountable},$$
there is a Cantor set $T\subset A$ with $f(T)\subset C$ and $f|_T$
injective. We may choose $C=-B$, where $B$ is the set in
Theorem~\ref{thm:main}.
}

\begin{theorem}\label{thm:smooth}
\smoothstatement
\end{theorem}

Note that $C$ depends only on $A$. Given $y \in \R$ apply
Theorem~\ref{thm:smooth} to $g(x) = f(x)-y$. Since $g' = f'$, we
get a Cantor set $T \subset A$ such that
\[
                    y-f(T) = -g(T) \subset -C,
\]
and $f$ is one-to-one on $T$.

\begin{figure}[ht]
\centering
\begin{tikzpicture}[x=1mm,y=1mm,font=\footnotesize]
  \draw[->] (-2,0)--(92,0) node[below] {$x$};
  \draw[->] (0,-2)--(0,44);
  \foreach \a in {0,1} \foreach \b in {0,1} \foreach \c in {0,1}
    \draw[line width=2pt,gray!60] ({8+54*\a+18*\b+6*\c},0)--++(3,0);
  \draw[line width=2pt,links] (8,0)--(11,0) (14,0)--(17,0);
  \draw[links,thick,domain=3:90,smooth,samples=60]
    plot (\x,{40-(\x-64)^2/100}) node[right] {$f$};
  \draw[densely dashed,gray] (8,0)--(8,8.64)--(0,8.64)
    (17,0)--(17,17.91)--(0,17.91);
  \draw[line width=2pt,links] (0,8.64)--(0,11.91) (0,15)--(0,17.91);
  \node[left] at (0,13.3) {$f(T)\subset C$};
  \node[below] at (12.5,-1) {$T$};
  \node[below] at (75,-1) {$K$};
  \fill (64,40) circle (.8) node[above] {$f'=0$};
\end{tikzpicture}
\caption{Theorem~\ref{thm:smooth} for a map with one critical point.
The bars indicate intervals covering the Cantor sets $K$, $T$ and
$f(T)$. We choose $T$ in the dark part of $K$, near a point $p$
where $f'(p)\ne0$. The map is one-to-one on $T$ and $f(T)$ lies
in the null set $C$ chosen before $f$ was given.}
\label{fig:smooth}
\end{figure}
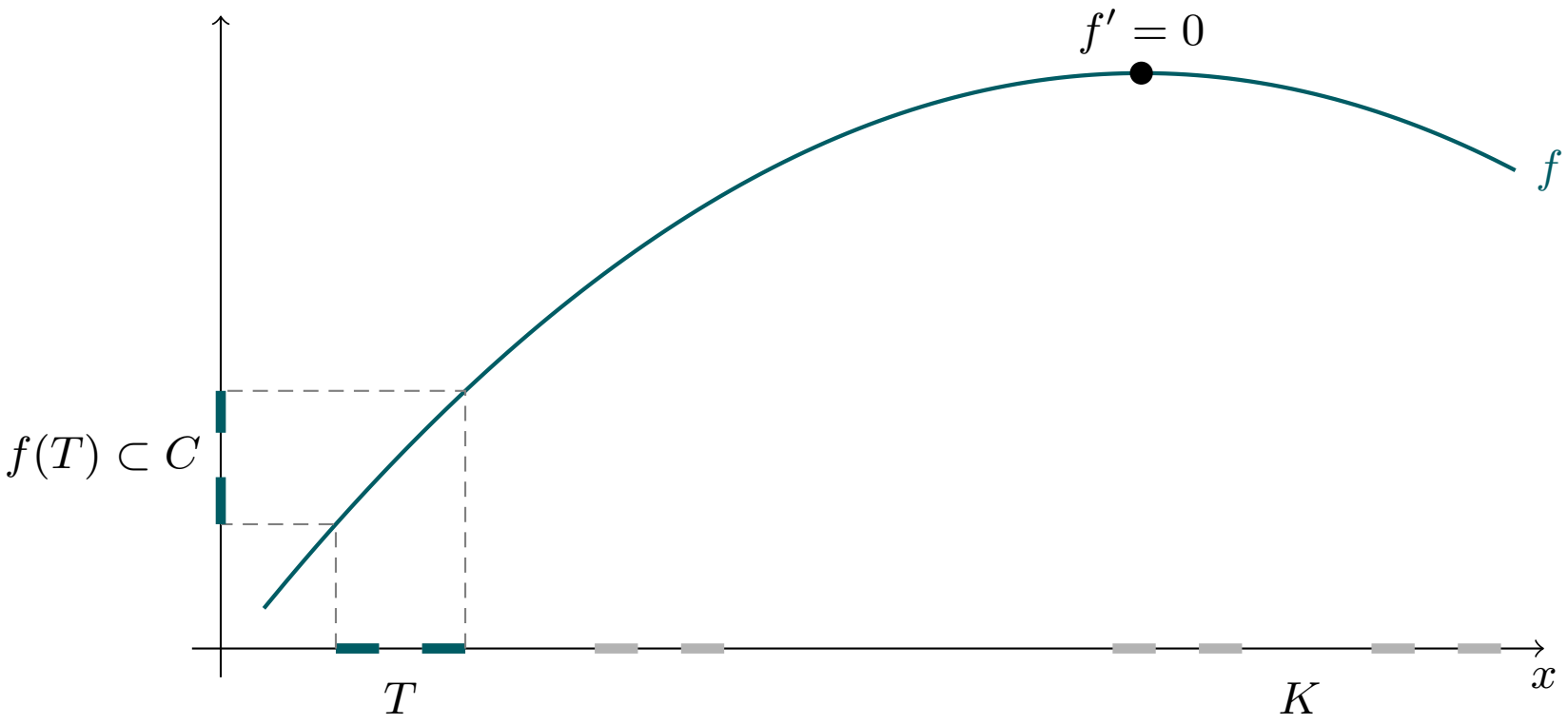

If $A = K$ is perfect, it suffices that $f'(p) \ne 0$ at \emph{one}
point $p \in K$ (see Figure~\ref{fig:smooth}). By continuity,
$f'$ does not vanish on some open interval $U$ about $p$.
Why is $K \cap U$ uncountable? Each singleton is nowhere dense
in $K$ because $K$ has no isolated points. Since $K$ is complete,
the Baire category theorem tells us that a countable union of
such sets has empty interior in $K$. But $K \cap U$ is nonempty
and relatively open in $K$.

When can we drop the H\"older condition on $f'$? Suppose that
we fix in advance a family $\F \subset C^1(J)$, compact for
uniform convergence of the functions and their first derivatives
on compact subintervals of $J$. On each such interval $I$ the
derivatives are then equicontinuous. In other words, given
$\varepsilon > 0$, we can choose $\delta > 0$ so that
\[
  |f'(x)-f'(z)| < \varepsilon
  \quad\text{for all }f \in \F\text{ and all }x,z \in I
  \text{ with }|x-z| < \delta.
\]

Suppose, as before, that for each $f \in \F$ there are uncountably
many $x \in A$ with $f'(x) \ne 0$. Proposition~\ref{prop:compact-C1}
gives a single compact null set $N$, now allowed to depend on
$\F$, such that for every $f \in \F$ and $y \in [0,1]$ there is a
Cantor set $T \subset A$ with $y-f(T) \subset N$ and $f|_T$
one-to-one. For the category version on the line, Jung and Lai
\cite{JLthin} allow all $C^1$ maps with nowhere vanishing derivative.

\subsection*{Convex and concave images}
Shmerkin and Yavicoli \cite[Corollary~3.10]{SY} proved that if
$A \subset [0,1]$ is Borel and has packing dimension greater than
$\frac12$, there exists a null $F_\sigma$ set $B$ such that
\[
              f(A)+B = \R
\]
simultaneously for all strictly increasing convex functions
$f\colon [0,1] \to \R$. We can drop the assumption on the dimension
of $A$. Moreover, it will suffice to have strict monotonicity
and convexity on some open interval $U$ with $A \cap U$ uncountable.
Outside $U$ we may define $f$ arbitrarily. This observation will
also allow us to deal with real analytic functions.

\newcommand{\convexstatement}{%
Let $A\subset\R$ be uncountable and analytic. There is a null
$F_\sigma$ set $B\subset\R$ with the following property. Let $U$ be
an open interval such that $A\cap U$ is uncountable. If a function
$f\colon A\to\R$ agrees on $A\cap U$ with a strictly monotone convex
or concave function on $U$, then for every $y\in\R$ there is a Cantor
set $T\subset A\cap U$ such that $y-f(T)\subset B$ and $f|_T$ is
injective. The set $B$ may be chosen to be the same as in
Theorem~\ref{thm:main}.
}

\begin{theorem}[Local convex images]\label{thm:convex}
\convexstatement
\end{theorem}

Why do we ask in \eqref{eq:sharp} that $f(A)$ be uncountable?
For any null set $B$, if $f(A)$ is countable then
\[
                f(A)+B = \bigcup_{z \in f(A)}(z+B)
\]
has measure zero. Even for the ternary Cantor set $K$ it does
not suffice that $f$ be nonconstant on $K$. Indeed, the function
$f\colon [0,1] \to \R$ given by
\[
 f(x) = \begin{cases}0&\text{if }0 \le x < 1,\\
                    1&\text{if }x = 1\end{cases}
\]
is convex and $f(K) = \{0,1\}$.

Here we used that $1$ is an endpoint of the domain. Suppose for
instance that $f$ is convex on $\R$, $K$ is perfect and $f$ is
nonconstant on $K$. As we will see, there is an open interval
$U$ intersecting $K$ on which $f$ is strictly monotone. We have just
seen that $K \cap U$ is uncountable. Since $f$ is one-to-one on
$K \cap U$, it follows that $f(K)$ is uncountable.

Could we use the null set from the smooth case for convex
functions as well? Suppose that $C_0$ is a null $F_\sigma$ set
such that for every $f$ satisfying the hypotheses of
Theorem~\ref{thm:smooth} there is a Cantor set $T \subset A$
on which $f$ is one-to-one and for which $f(T) \subset C_0$.
Would $B = -C_0$ then work in Theorem~\ref{thm:convex}? Take $y = 0$ and
let $F$ be strictly increasing and convex on $\R$. We would need
$F(T) \subset C_0$ for some Cantor set $T \subset A$. In particular,
$C_0$ would have to intersect $F(A)$. Yet in
Proposition~\ref{prop:separation} we give a Cantor set $K$ of
packing dimension zero, such a set $C_0$ for $A = K$ and a strictly
increasing convex $C^1$ function $F$ for which
\[
                       C_0 \cap F(K) = \varnothing.
\]
In this example $F'$ is continuous, but its restriction to $K$
is not H\"older of any positive order.

To obtain a single set for all three theorems we construct
$C_0$ for the smooth functions and $B_0$ for the convex and
concave functions separately. We then take
\[
                         B = B_0 \cup (-C_0).
\]
Indeed, $B$ contains $B_0$ and $-B$ contains $C_0$, so we keep
the Cantor sets obtained in both constructions.

\subsection*{Which sets are full measure universal?}
Suppose that $A \subset \R$ is full measure universal and let
$K \subset \R$ be a nonempty perfect set. By \eqref{eq:scales}
there is a set of full measure containing no affine copy of $K$.
Since it contains an affine copy of $A$, we must have
$K \setminus A \ne \varnothing$. How large must $K \setminus A$ be?

\begin{corollary}\label{cor:analytic}
An analytic subset of $\R$ is full measure universal if and only if it
is countable. More generally, if $A \subset \R$ is full measure universal,
then every nonempty perfect set contains a Cantor set disjoint from $A$.
\end{corollary}

\begin{proof}
We prove the second assertion first. Let $A$ and $K$ be as above.
Since $K$ is closed and uncountable, we can apply
Theorem~\ref{thm:smooth} to $K$. The null set $C$ given by this
theorem depends only on $K$. Since $\R \setminus C$ has full
measure, there are $u \in \R$ and
$t \in \R \setminus \{0\}$ such that
\[
                      u+tA \subset \R \setminus C.
\]
For these values of $u$ and $t$, the function $f(x) = u+tx$
satisfies $f' = t \ne 0$ on $K$. Theorem~\ref{thm:smooth} therefore
gives a Cantor set
$T \subset K$ such that $u+tT \subset C$. Thus $u+tT$ and $u+tA$
are disjoint. By injectivity, $T \subset K \setminus A$.

If $A$ were uncountable and analytic, Souslin's perfect set theorem
for analytic sets \cite[Theorem~29.1]{Kechris} would give a Cantor
set $K \subset A$, a contradiction. Conversely, every countable
set is full measure universal by the translation argument at the
beginning of the introduction.
\end{proof}

\begin{remark*}
Corollary~\ref{cor:analytic} implies that even some uncountable sets
containing no nonempty perfect subset, such as Bernstein sets, fail
to be full measure universal. Recall that $A \subset \R$ is a
\emph{Bernstein set} if both $A$ and $\R \setminus A$ intersect every
nonempty perfect set. Such a set $A$ contains no nonempty perfect
set, yet there is no Cantor set disjoint from $A$. In particular
$A$ is uncountable, since the complement of any countable subset
of $\R$ is an uncountable Borel set and hence contains a Cantor set
by Souslin's perfect set theorem for analytic sets
\cite[Theorem~29.1]{Kechris}.
\end{remark*}

\subsection*{Idea of the proof of (\ref{eq:scales}) in Theorem~\ref{thm:main}}
Let us return to the affine case of Theorem~\ref{thm:main}.
Here $A \subset \R$ is uncountable and analytic, so by Souslin's
perfect set theorem for analytic sets \cite[Theorem~29.1]{Kechris}
it contains a Cantor set $K$. To prove \eqref{eq:scales} it suffices to find a null
$F_\sigma$ set $C$ intersecting every affine copy of $K$. Indeed,
given $y \in \R$ and $\lambda \ne 0$ we can take
$c \in C \cap (K-y)/\lambda$. Then $y+\lambda c \in K$, so for
$B = -C$ we have $y \in K+\lambda B \subset A+\lambda B$.

Let us first consider the maps
\[
           f(x) = u+tx,\qquad |u| \le 1,\quad 1 \le t \le 3/2.
\]
Fix a nonempty relatively open set $V \subseteq K$. We want to
find a set $H$ of arbitrarily small measure such that
\[
             H \cap f(V) \ne \varnothing\qquad\text{for every such }f.
\]
Could we choose just one $x \in V$ and put all the points $f(x)$
in $H$? Even taking $t = 1$ we would have to put $[x-1,x+1]$ in $H$.
We will choose finitely many points of $V$ and, once we are given
$u,t$, decide which of them to use. More precisely, for an integer
$n \ge 8$ we choose $2^n$ points. Each of $n$ successive choices
between two pieces of $V$ will leave us with half the points, until
we are left with one $x$ for which $f(x) \in H$.

Choose any two points $a < b$ in $V$ and put $d = b-a$. The first
choice will be between
\[
  V_0 = V \cap \left(a-\frac d{3n},a+\frac d{3n}\right)
  \quad\text{and}\quad
  V_1 = V \cap \left(b-\frac d{3n},b+\frac d{3n}\right).
\]
We think of $V$ as the root of a binary tree with children $V_0$
and $V_1$. A \emph{left turn} means that we look for $x$ in $V_0$,
near $a$. A \emph{right turn} means that we look for $x$ in $V_1$,
near $b$.

How do we decide which way to go for $f$? Since
$f(b)/d-f(a)/d = t$, the difference is independent of $u$ and
of the pair $a,b$. We work on a circle of length two. Fix a
shift $s \in [0,2)$ and put
\[
          r(y) = \frac yd+s\pmod 2
          \qquad\text{for all }y \in \R.
\]
We use the same $s$ for all the maps at this pair. Whatever
$s$ we choose, $r(f(b)) = r(f(a))+t$ on the circle. We will use
the freedom to choose $s$ to make $|H|$ small.

Taking representatives in $[0,2)$, we turn left if
$r(f(a)) \in [0,2-t]$. Otherwise we turn right. In this case
$2-t < r(f(a)) < 2$, so
\[
            r(f(b)) = r(f(a))+t-2 \in (0,t).
\]

\begin{figure}[ht]
\centering
\begin{tikzpicture}[font=\footnotesize,x=1mm,y=1mm]
  \foreach \h/\w/\p in {19/35/80,0/65/45}{
    \draw[gray] (0,\h)--(100,\h);
    \draw[links,line width=2pt] (0,\h)--(\w,\h);
    \draw[links,thick] (0,\h-1.3)--(0,\h+1.3)
      (\w,\h-1.3)--(\w,\h+1.3);
    \draw[gray] (100,\h-1.3)--(100,\h+1.3);
    \node[below=2pt] at (0,\h) {$0$};
    \node[below=2pt] at (100,\h) {$2$};
    \fill[white] (\p,\h) circle (1.3);
    \fill (\p,\h) circle (.88);
  }
  \node[left=8pt] at (0,19) {$r(f(a))$};
  \node[left=8pt] at (0,0) {$r(f(b))$};
  \node[below=2pt] at (35,19) {$2-t=0.7$};
  \node[below=2pt] at (65,0) {$t=1.3$};
  \node[above=2pt] at (80,19) {$1.6$};
  \node[above=2pt] at (45,0) {$0.9$};
\end{tikzpicture}
\caption{A right turn for $a=0$, $b=1$, $f(x)=1.3x$ and $s=1.6$.
In each row we identify $0$ and $2$. Since $r(f(a))=1.6$
lies outside $[0,0.7]$, we turn right. Adding $1.3$ modulo two
gives $r(f(b))=0.9\in[0,1.3]$.}
\label{fig:circle}
\end{figure}
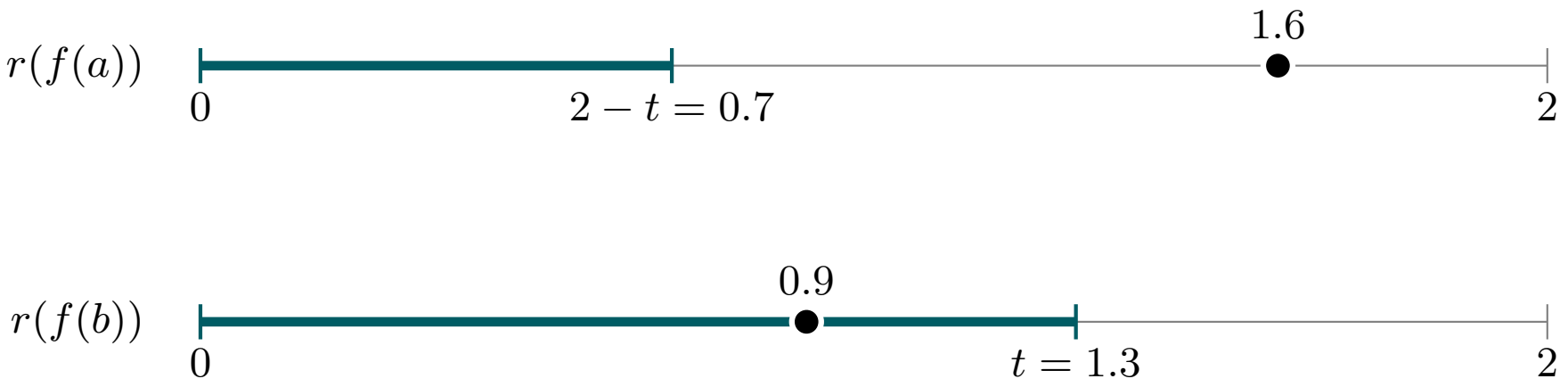

Let us change only the translation in Figure~\ref{fig:circle}.
There we took $f(x) = 1.3x$ and turned right. For
$f(x) = 0.8+1.3x$, with the same $a,b$ and $s$, we get instead
\[
        r(f(a)) = 0.8+1.6-2 = 0.4 \le 0.7 = 2-t
\]
and turn left. Thus even for one fixed slope we may have to
continue in either of the two pieces.

What do we gain by taking such small pieces? Suppose we turn
left. We know that $r(f(a)) \in [0,2-t]$, but the point we will
end up with need not be $a$. All we know about it so far is that
it belongs to $V_0$. This suffices, since for every $x \in V_0$
\[
    \left|\frac{f(x)}{d}-\frac{f(a)}{d}\right|
       = t\,\frac{|x-a|}{d}
       < \frac{t}{3n} \le \frac{1}{2n}.
\]
Hence on the circle $r(f(x))$ is at distance at most $1/(2n)$
from $[0,2-t]$. If we turn right, applying the same estimate
with $b$ in place of $a$ we get that $r(f(x))$ is within
$1/(2n)$ of $[0,t]$ for every $x \in V_1$.

\begin{figure}[ht]
\centering
\begin{tikzpicture}[x=1mm,y=1mm,font=\footnotesize]
  \draw[gray] (-12,17)--(132,17);
  \draw[<->] (0,24)--node[above] {$d=b-a$} (120,24);
  \foreach \x in {-5,5,115,125}{
    \draw[gray,densely dashed] (\x,0)--(\x,17);
  }
  \foreach \x in {0,120}{
    \foreach \h in {0,17}{
      \draw[links,line width=1.45pt] (\x-5,\h)--(\x+5,\h);
      \foreach \w in {-5,5}
        \draw[links,fill=white] (\x+\w,\h) circle (.67);
    }
  }
  \fill (0,17) circle (.8) node[above=1pt] {$a$};
  \fill (120,17) circle (.8) node[above=1pt] {$b$};
  \fill (-3,0) circle (.72) node[below=2pt] {$a_0$};
  \fill (3,0) circle (.72) node[below=2pt] {$b_0$};
  \fill (117.5,0) circle (.72) node[below=2pt] {$a_1$};
  \fill (123,0) circle (.72) node[below=2pt] {$b_1$};
  \node[right] at (7,0) {pair in $V_0$};
  \node[left] at (113,0) {pair in $V_1$};
\end{tikzpicture}
\caption{The first two levels, drawn to the same scale for $n=8$.
Each open interval has radius $d/24$. Intersecting the intervals
with $V$ gives $V_0$ and $V_1$. The lower row shows the next pair
of points in each piece.}
\label{fig:split}
\end{figure}
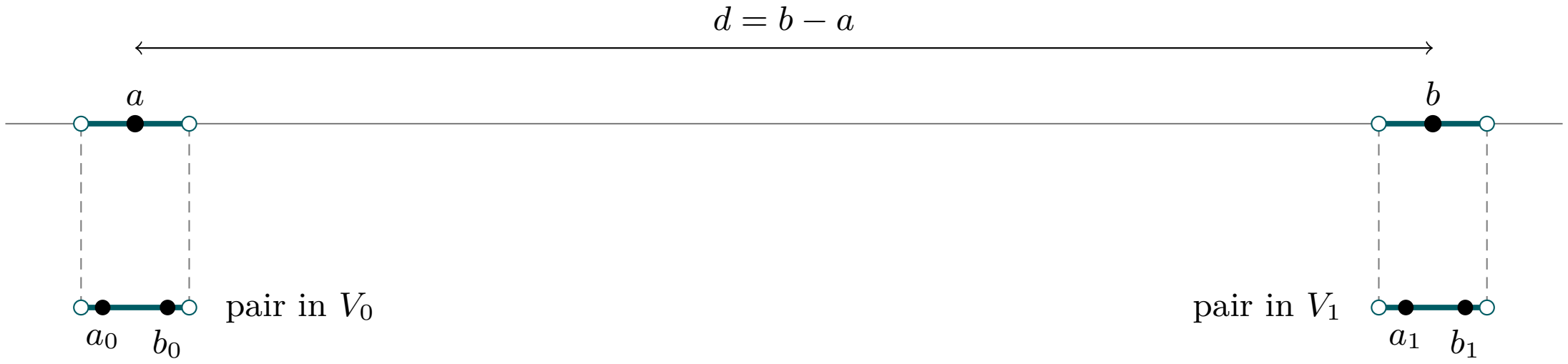

For the next step we therefore choose both a pair $a_0 < b_0$
in $V_0$ and a pair $a_1 < b_1$ in $V_1$ (Figure~\ref{fig:split}).
Both pieces are nonempty and relatively open in $K$ and $K$ has
no isolated points. In our example we will use the first pair
for $0.8+1.3x$ and the second one for $1.3x$.

Repeat this procedure $n$ times, starting at the root. In
each piece $V_v$ before level $n$ we have a pair $a_v < b_v$
and we use $d_v = b_v-a_v$ in place of $d$ to define $V_{v0}$
and $V_{v1}$. Choose a shift $s_v$ for each such pair and a point
in each of the $2^n$ pieces of the last generation. We have made
all these choices before being given $f$. Write
\[
       r_v(y) = \frac{y}{d_v}+s_v\pmod 2
                             \qquad\text{for }y \in \R.
\]

For instance, starting with $f(x) = 1.3x$ in Figure~\ref{fig:circle}
we chose $V_1$. To decide between $V_{10}$ and $V_{11}$ we now
compute
\[
          r_1(f(a_1)) = \frac{1.3a_1}{b_1-a_1}+s_1\pmod 2 .
\]
We choose $V_{10}$ if this number is in $[0,0.7]$, and $V_{11}$
otherwise. In general, after $n$ steps with $f(x) = u+tx$, take
the point $x$ fixed in the last piece of the path.

How much do the turns we made tell us about $y = f(x)$?
Suppose we turned right at $v$. Since $x \in V_{v1}$, we have,
modulo two,
\[
 r_v(y) = \underbrace{r_v(f(a_v))+t-2}_{r_v(f(b_v))\, \in \,(0,t)}
                  + \frac{f(x)-f(b_v)}{d_v},
\]
where we used the representative of $r_v(f(a_v))$ in $[0,2)$.
The absolute value of the last term is less than $1/(2n)$.
Thus $r_v(y)$ is within $1/(2n)$ of $[0,t]$. If we turned
left, $x \in V_{v0}$ and the same estimate with $a_v$ gives
that $r_v(y)$ is within $1/(2n)$ of $[0,2-t]$. These estimates
hold at \emph{every} vertex along the path.

We can now describe $H$ without using $f$. Since $K$ is compact,
$M = \max_{x \in K}|x|$ is finite. For $|u| \le 1$ and
$1 \le t \le 3/2$ we have $|u+tx| \le 1+3M/2$ for all $x \in K$,
so we need only consider $y$ in $D = [-1-3M/2,1+3M/2]$.
Include $y \in D$ in $H$ if for some $t \in [1,3/2]$ there is
a path of length $n$ along which
\[
 \begin{array}{ll}
 \operatorname{dist}(r_v(y),[0,2-t]) \le 1/n&\text{at each left turn},\\
 \operatorname{dist}(r_v(y),[0,t]) \le 1/n&\text{at each right turn}.
 \end{array}
\]
We take distances on the circle. For given $y,t$ we may
be able to turn both ways, just one way, or neither. For instance,
if $r_v(y) = 0$ both turns are allowed. We need just one path but we have to use the
same $t$ all along it. For $y = f(x)$ we have such a path,
namely the one leading to $x$, with $t$ the slope of $f$.
In particular $H$ intersects every $f(V)$, whatever the shifts.

We have not yet used our freedom to choose the shifts. Let us
take them independently and uniformly in $[0,2)$. Now fix
$y \in D$. At each $v$ we have added a constant $y/d_v$ to
$s_v$ on the circle. Hence the $r_v(y)$'s are again independent
and uniform. In particular,
\[
        \mathbb P(y \in H) = q_{n,1/n}([1,3/2]),
\]
where the right hand side denotes the probability of finding a
path and a common slope in $[1,3/2]$ with error at most $1/n$.
It is independent of $y$ and of all the $d_v$'s. So by Fubini
\[
       \mathbb E|H| = \int_D\mathbb P(y \in H)\,dy
                    = |D|q_{n,1/n}([1,3/2]).
\]
Lemma~\ref{lem:survival} gives that this tends to zero as
$n \to \infty$. Taking $n$ large enough we therefore find a
choice of shifts for which $|H|$ is as small as we wish.

How do we pass to a null set? We cannot just intersect the
sets $H$ obtained for different values of $n$, since the points
of $f(V)$ in these sets need not be the same. We will use that
we can repeat the construction in every nonempty relatively open
subset of $K$, in particular in smaller pieces of $V$. By outer
regularity we can take an open set containing $H$ with arbitrarily
small increase in measure. Moreover, the maps on $K$ form a
compact family in the uniform norm, since they depend continuously
on $(u,t)$ in a compact rectangle. We can therefore apply
Lemma~\ref{lem:compact}, which gives us a compact null set $C_*$
intersecting all these $f(K)$.

To remove the restrictions on $u$ and $t$ we use countably many
copies of $C_*$. Given $u \in \R$ and $t \ne 0$, first choose a
nonzero rational $c$ such that $1 \le t/c \le 3/2$ and then an integer
$k = \lfloor u/c\rfloor$. Since $0 \le u/c-k < 1$, there is an $x \in K$
such that
\[
             (u/c-k)+(t/c)x \in C_*,
             \qquad\text{so}\qquad u+tx \in c(k+C_*).
\]
Taking the union of $c(k+C_*)$ over all $c \in \Q \setminus \{0\}$
and $k \in \Z$ we obtain the required null $F_\sigma$ set $C$.

Which other functions can we use? As in the affine case we
assume that all the images $f(K)$ are contained in a fixed compact
interval $D$. At a pair $a_v < b_v$ the difference
$r_v(f(b_v))-r_v(f(a_v))$ on the circle is the secant slope
\[
                  t_v = \frac{f(b_v)-f(a_v)}{b_v-a_v}
\]
taken modulo two. For an affine map we had $t_v = t$ for all
$v$. Let us give two ways of dealing with the variation of $t_v$.

Suppose the derivatives take values in $[1,3/2]$ and are
equicontinuous on an interval containing $K$. Fix $p \in V$ and
choose all pairs sufficiently close to $p$ that, by the mean
value theorem, $|t_v-f'(p)| \le 1/(3n)$ at every vertex before
level $n$, for every $f$ in the family. In deciding which way
to go we use $f'(p)$ instead of $t$. On the left the error is
still at most $1/(2n)$. On the right we now have to add
$|t_v-f'(p)|$, so the error is at most
\[
                  \frac{1}{2n}+\frac{1}{3n} < \frac{1}{n}.
\]
This is why we allowed $1/n$ in the definition of $H$.

Suppose instead that $f$ is convex with all its secant slopes
in $[1,3/2]$. Even nearby secants may have quite different
slopes. We use $t_v$ at $v$ to decide which way to go, leaving
the choice of a common slope until the last step. Indeed,
\[
 \begin{array}{ll}
     [0,2-t_v] \subseteq [0,2-t'] &\text{for }1 \le t' \le t_v,\\
     {}[0,t_v] \subseteq [0,t'] &\text{for }t_v \le t' \le 3/2 .
 \end{array}
\]
So after a left turn we can decrease the slope, and after a
right turn we can increase it. We therefore choose $a_v,b_v$
so that there are still points of the piece sufficiently close
to $a_v$ on its left and to $b_v$ on its right, keeping only
these points in the respective children. By convexity all later
secants in the left child have slope at most $t_v$, and those
in the right child have slope at least $t_v$. Thus the slope
of the \emph{last} secant works at all the preceding vertices.

Section~\ref{sec:tree} gives the probability estimate and
Section~\ref{sec:small} applies it to both families of maps.
In Section~\ref{sec:null} we pass from small sets to a single null
set and prove the three theorems. We also show that for compact
subsets of the line a local form of the Erd\H{o}s similarity
conjecture implies the full measure version
(Corollary~\ref{cor:local-affine}). In Section~\ref{sec:examples}
we prove the periodic version of the result for all uncountable
sets and give further applications and examples on the line.
Section~\ref{sec:higher} treats smooth maps in higher dimensions.

\section{A probability estimate for a common slope}\label{sec:tree}

Fix $y \in D$. What is the probability that $y$ belongs to the
set $H$ of the introduction? We have to find a path and a
\emph{single} slope $t$ for which $r_v(y)$ satisfies the
corresponding inequality at every step of the path. The random
variables $r_v(y)$ are independent and uniform on the circle, so
we can forget about $y$ and the distances $d_v$ and work directly
with independent random variables $r_v$. We allow an error
$\delta$ in place of $1/n$. We will also allow the slopes to
range over a closed subinterval of $[1,3/2]$, since the first
turn may already restrict the choice of $t$.

We work on $\T = \R/(2\mathbb Z)$, with the usual length, so
$|\T| = 2$. For $t \in [1,3/2]$ put
\[
       L_t = [0,2-t] \quad \text{and} \quad R_t = [0,t].
\]
Recall that if $r \in \T$ then
\begin{equation}\label{eq:step}
           r \notin L_t \quad \Longrightarrow \quad r+t \in R_t.
\end{equation}
Indeed, taking $0 \le r < 2$, we have $2-t < r < 2$ in this case,
so $0 < r+t-2 < t$.
We also have, for $s,t \in [1,3/2]$,
\begin{equation}\label{eq:nested}
     s \le t \quad \Longrightarrow \quad L_s \supseteq L_t
                         \quad\text{and}\quad R_s \subseteq R_t .
\end{equation}
Given an arc $I \subset \T$ and $\delta \ge 0$, we denote its
closed $\delta$-neighbourhood by
\[
       I^{[\delta]} = \{r \in \T:\operatorname{dist}_{\T}(r,I) \le \delta\}.
\]
In particular, $I^{[0]} = \overline I$. Both $L_t$ and $R_t$ are
closed, so $L_t^{[0]} = L_t$ and $R_t^{[0]} = R_t$.

Consider the binary tree $\bigcup_{j = 0}^n \tree^j$ of depth $n$.
A vertex $v$ at level $j$ is a word of length $|v| = j$.
The empty word $\varnothing$ is the root. The vertices at level
$n$ are the \emph{leaves}. The remaining vertices, those with
$|v| < n$, are the \emph{internal vertices}. Each has two children,
$v0$ on the left and $v1$ on the right.

To each internal vertex $v$ we assign a random variable $r_v$
uniformly distributed on $\T$, independently of the others.
Thus $\mathbb P(r_v \in I) = |I|/2$ for every arc $I \subset \T$.
We use the same $r_v$ to test both possible turns at $v$.

Fix $\delta \ge 0$. We say that a path from the root to level $n$
\emph{passes at $t$} if for every pair of consecutive vertices
$v,vi$ on the path we have
\[
      r_v \in
      \begin{cases}
           L_t^{[\delta]} & \text{if }i = 0,\\
           R_t^{[\delta]} & \text{if }i = 1.
      \end{cases}
\]
Take for instance $\delta = 0$. Suppose we are at $v$ and
$r_v = 3/4$. If we go to the left we have to take $t$ with
$3/4 \le 2-t$, i.e., $t \le 5/4$. Suppose now that
$r_{v0} = 11/8$. If we had started at $v0$, we could go to the
right for any $t \in [11/8,3/2]$. We cannot do this after the
first turn, since $5/4 < 11/8$ and we have to use the same $t$
all along the path.

This is why we consider, for every closed interval
$J = [a,b]$ with $1 \le a \le b \le 3/2$, the probability
\[
 q_{n,\delta}(J) = \mathbb P\{\text{some path to level }n
                               \text{ passes at some }t \in J\}.
\]
While $\delta$ is fixed we write $q_n(J)$ for $q_{n,\delta}(J)$.
Thus, for example, $q_n(\{t\})$ is the probability of finding a
path for a prescribed $t$, still with error at most $\delta$.

Note that we are allowing uncountably many choices for $t$ if
$a < b$. To see that the event is measurable, fix one of the
$2^n$ paths and consider all the pairs $((r_v)_v,t)$ for which
it passes, with $t \in J$. Each condition on the path is closed,
as the distance from $r_v$ to the corresponding arc is continuous
in $r_v$ and $t$ (the endpoints of the arc depend continuously
on $t$). Thus we have a closed subset of the compact
space $\T^{2^n-1} \times J$. Projecting onto $\T^{2^n-1}$ gives
a compact set, and the event in question is the finite union of
these projections.

\begin{lemma}\label{lem:survival}
Let $J=[a,b]\subseteq[1,3/2]$ be a nonempty closed interval, put
$w=|J|=b-a$ and let $0\le\delta\le1/8$ and $n\ge1$. If $w>0$, then
\[
               q_n(J)\le (1+2\delta)^n
                    \frac{8w}{\log(1+nw)}.
\]
If $J=\{t\}$, so that $w=0$, the bound reads
$q_n(\{t\})\le (1+2\delta)^n\,8/n$. Here $8/n$ is the limit
of $8w/\log(1+nw)$ as $w\downarrow0$, since
$\log(1+nw)/(nw)\to1$.

In particular, for $J=[1,3/2]$, $n\ge8$ and $\delta=1/n$,
\begin{equation}\label{eq:survival}
                  q_{n,1/n}([1,3/2])\le \frac{4e^2}{\log(1+n/2)}.
\end{equation}
\end{lemma}

We will only use that $q_{n,1/n}([1,3/2])$ tends to zero as
$n \to \infty$. We prove the estimate by induction on $n$. Note
that, on passing from a tree of depth $n+1$ to either of its
subtrees of depth $n$, we may have to change $J$, as in the
example above, but the error allowed at each vertex is unchanged.
So we keep $\delta$ fixed, prove the estimate for all $J$ at
once and only then take $\delta = 1/n$.

\begin{proof}
Write $c = 1+2\delta$. In a tree of depth $n+1$ let $E_i$ be the
event that there is a path starting with $i$ which passes at some
$t \in J$, for $i = 0,1$. Then $q_{n+1}(J) = \mathbb P(E_0 \cup E_1)$.

Suppose we are given the value $r$ of $r_\varnothing$. Which
$t$'s can we use in each subtree? It is convenient to cut the
circle at $-\delta$ and take $-\delta \le r < 2-\delta$.
Indeed if we cut it at $0$, for $\delta > 0$ we have to include
$[2-\delta,2)$ in both arcs. Taking representatives as above,
since $\max\{t,2-t\}+\delta \le 3/2+\delta < 2-\delta$, we have
\[
 L_t^{[\delta]} = [-\delta,2-t+\delta],\qquad
 R_t^{[\delta]} = [-\delta,t+\delta].
\]
In either case $r \ge -\delta$. Hence the only condition on $t$
is $r \le 2-t+\delta$ for a left turn and $r \le t+\delta$ for a
right turn. This leaves us, respectively, with
\[
 J_0(r) = \{t \in J : t \le 2+\delta-r\},\qquad
 J_1(r) = \{t \in J : t \ge r-\delta\}.
\]
For example, $J_0(r) = J$ up to $r = 2-b+\delta$. From there up
to $r = 2-a+\delta$ we have $J_0(r) = [a,2+\delta-r]$, and afterwards
$J_0(r) = \varnothing$. Similarly, $J_1(r) = J$ up to $r = a+\delta$,
then $J_1(r) = [r-\delta,b]$ up to $r = b+\delta$, and afterwards
$J_1(r) = \varnothing$ (Figure~\ref{fig:slopes}).

\begin{figure}[ht]
\centering
\begin{tikzpicture}[x=1cm,y=1cm,font=\footnotesize]
  \foreach \shiftx/\name/\xmax in {0/{Left turn}/4.6,6.75/{Right turn}/6.12}{
    \begin{scope}[xshift=\shiftx cm]
      \node[font=\small] at (2.34,2.13) {\name};
      \draw[->] (-.32,0)--(\xmax,0) node[right] {$r$};
      \draw[->] (-.32,-.04)--(-.32,1.95) node[above] {$t$};
      \draw (-.38,0) node[left] {$a$}--(-.26,0)
            (-.38,1.5) node[left] {$b$}--(-.26,1.5);
      \draw[gray,densely dashed] (-.26,1.5)--(0,1.5);
      \draw (0,0)--(0,-.08) node[below] {$-\delta$};
    \end{scope}
  }
  \filldraw[fill=links!10,draw=links,thick] (0,0)--(0,1.5)--(2.24,1.5)--(3.92,0)--cycle;
  \draw[gray,densely dashed] (2.24,0)--(2.24,1.5);
  \draw (2.24,0)--(2.24,-.08) node[below] {$2-b+\delta$};
  \draw (3.92,0)--(3.92,-.08) node[below] {$2-a+\delta$};
  \begin{scope}[xshift=6.75cm]
    \filldraw[fill=links!10,draw=links,thick] (0,0)--(0,1.5)--(5.6,1.5)--(3.92,0)--cycle;
    \draw[gray,densely dashed] (3.92,0)--(3.92,1.5) (5.6,0)--(5.6,1.5);
    \draw (3.92,0)--(3.92,-.08) node[below] {$a+\delta$};
    \draw (5.6,0)--(5.6,-.08) node[below] {$b+\delta$};
  \end{scope}
  \foreach \x/\y/\z in {1.12/0/1.5,3.08/0/.75,8.71/0/1.5,11.51/.75/1.5}{
    \draw[links,line width=1.5pt] (\x,\y)--(\x,\z);
    \fill[links] (\x,\y) circle (1.7pt) (\x,\z) circle (1.7pt);
  }
\end{tikzpicture}
\caption{A vertical slice at $r$ gives $J_0(r)$ on the left
and $J_1(r)$ on the right. A left turn can lower the upper
endpoint of $J$, and a right turn can raise the lower endpoint.
Here $J=[1,3/2]$ and $\delta=1/12$.}
\label{fig:slopes}
\end{figure}
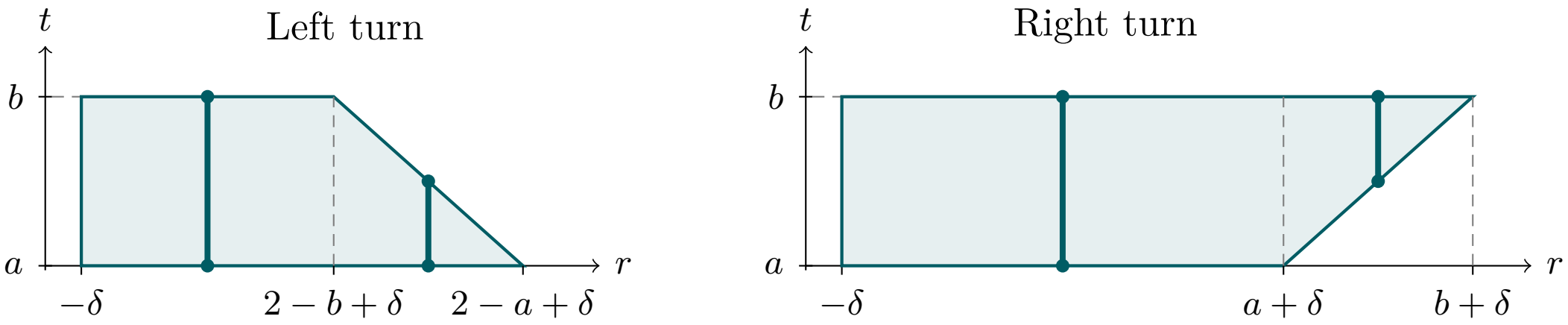

We still have to go down $n$ levels in the subtree rooted at $i$,
using some $t \in J_i(r)$. The variables $r_{iv}$ for $|v| < n$
are independent of $r_\varnothing$, so that
\[
 \mathbb P(E_i\mid r_\varnothing = r) = q_n(J_i(r))
        \qquad\text{for }i = 0,1,
\]
where $q_n(\varnothing) = 0$. Let us integrate in $r$. In the two
rectangles in Figure~\ref{fig:slopes} the integrand is $q_n(J)$.
Their bases have lengths $2-b+2\delta$ and $a+2\delta$. In the
triangles take $v = |J_i(r)|$, which decreases from $w$ to $0$
with $dv = -dr$. In the first triangle $J_i(r) = [a,a+v]$, and in
the second $J_i(r) = [b-v,b]$. For $a = b$ there is no triangular
part. As $r$ has density $1/2$, we obtain
\begin{align*}
 \mathbb P(E_0)&=\frac{2-b+2\delta}{2}q_n(J)
                   +\frac12\int_0^w q_n([a,a+v])\,dv,\\
 \mathbb P(E_1)&=\frac{a+2\delta}{2}q_n(J)
                   +\frac12\int_0^w q_n([b-v,b])\,dv .
\end{align*}
Both integrands are nondecreasing in $v$, by inclusion of
the intervals of slopes.

What do we gain when we can go both ways? For $0 \le r \le 1/2$
we have $r \le 2-t$ and $r \le t$ for every $t \in [1,3/2]$. In
particular $J_0(r) = J_1(r) = J$, even when $J$ is a singleton.
On this interval of $r$'s we are asking for a path passing at
some $t \in J$ in each of two independent trees of depth $n$.
The two values of $t$ need not agree. The probability is therefore
$q_n(J)^2$, since the two families $(r_{0v})_{|v| < n}$ and
$(r_{1v})_{|v| < n}$ are independent of one another and of
$r_\varnothing$. Considering just this interval, of probability
$(1/2)/2 = 1/4$, we get
\[
 \mathbb P(E_0 \cap E_1)
 \ge \mathbb P(E_0 \cap E_1 \cap \{0 \le r_\varnothing \le 1/2\})
 = \frac14 q_n(J)^2.
\]
Now
\[
 q_{n+1}(J) = \mathbb P(E_0)+\mathbb P(E_1)-\mathbb P(E_0 \cap E_1).
\]
The coefficient of $q_n(J)$ in the sum is
$(2-b+2\delta+a+2\delta)/2 = c-w/2$. Hence
\begin{align}
 q_{n+1}(J)
 &\le (c-w/2)q_n(J)-\tfrac14 q_n(J)^2 \notag\\
 &\qquad+\tfrac12\int_0^w
  \bigl(q_n([a,a+v])+q_n([b-v,b])\bigr)\,dv . \label{eq:rec}
\end{align}

Let $u_n(J) = c^{-n}q_n(J)$. Dividing \eqref{eq:rec} by
$c^{n+1}$ we get $-c^{n-1}u_n(J)^2/4$ for the quadratic term.
Since $n \ge 1$ and $c \ge 1$, it follows that
\begin{align*}
 u_{n+1}(J) \le {} &
 \left(1-\frac{w}{2c}\right)u_n(J)-\frac14 u_n(J)^2\\
 &+\frac1{2c}\int_0^w \big(u_n([a,a+v])+u_n([b-v,b])\big)\,dv .
\end{align*}
We would like to bound $u_n(J)$ by a function $F_n(w)$ of
the length of $J$. With such a bound the integral term is at most
$\frac1c\int_0^w F_n(v)\,dv$. If we could take $F_n(w)$ to be a
multiple of $w$, we would have
\[
                 \int_0^w F_n(v)\,dv = \frac w2F_n(w),
\]
which would cancel the term $-wF_n(w)/(2c)$. But even for one
prescribed slope we have positive probability of finding a path,
so $F_n(0)$ has to be positive. We will see that for
\[
 F_n(w) = \frac{8w}{\log(1+nw)} \quad\text{for }w > 0,
       \qquad F_n(0) = \frac8n,
\]
what is left over is at most $F_n(w)^2/8$.

Let us prove by induction that $u_n(J) \le F_n(w)$. As
$\log(1+nw) \le nw$ we have $F_n(w) \ge 8/n$. Thus for $n \le 8$
there is nothing to prove, since $u_n(J) \le 1$. Suppose we have
the bound at level $n \ge 8$ for all $J$. We may assume that
$F_{n+1}(w) < 1$, since otherwise $u_{n+1}(J) \le 1$ suffices.
Comparing the concave function $x \mapsto \log(1+xw)$ with the
chord joining its values at $0$ and $n+1$, we get at $x = n$
\[
 \log(1+nw) \ge \frac{n}{n+1}\log(1+(n+1)w),
 \qquad F_n(w) \le \left(1+\frac1n\right) F_{n+1}(w) \le \frac98 .
\]
The comparison of $F_n$ and $F_{n+1}$ also holds at $w = 0$
by continuity. The bound $F_n(w) \le 9/8$ allows us to apply the
induction hypothesis to the first two terms together. Indeed,
on $[0,9/8]$ the function
$z \mapsto (1-w/(2c))z-z^2/4$ has derivative at least
$1-1/4-9/16 > 0$, as $w \le 1/2$. Applying the induction hypothesis
also inside the integral we obtain
\begin{equation}\label{eq:ind}
 u_{n+1}(J) \le F_n(w)-\tfrac14F_n(w)^2
       +\frac1c\left(\int_0^w F_n(v)\,dv-\frac w2F_n(w)\right).
\end{equation}
We use half of the quadratic term for the expression in parentheses
and the other half for $F_n(w)-F_{n+1}(w)$. Suppose $w > 0$ and put
$D_s = \log(1+snw)$ for $0 \le s \le 1$ and $D = D_1$.
The function $s \mapsto D_s$ is concave on $[0,1]$, so
$D_s \ge (1-s)D_0+sD_1 = sD$. Also, $D-D_s \le \log(1/s)$ for $0 < s \le 1$,
since $s(1+nw) \le 1+snw$. Substituting $v = sw$ we obtain
\begin{align*}
\int_0^w F_n(v)dv-\frac{w}{2}F_n(w)&=8w^2\int_0^1\frac{s(D-D_s)}{D D_s}ds\\
&\le \frac{8w^2}{D^2}\int_0^1\log\frac{1}{s}ds = \frac{1}{8}F_n(w)^2,
\end{align*} and the left side is nonnegative. Next let
$D' = \log(1+(n+1)w)$, so that
$$D'-D = \log\left(1+\frac{w}{1+nw}\right) \le w$$
and
$$F_n(w)-F_{n+1}(w) = 8w\frac{D'-D}{DD'} \le \frac{8w^2}{D^2} = \frac{1}{8}F_n(w)^2.$$
For $w = 0$ the term in parentheses is zero and
$$F_n(0)-F_{n+1}(0) = \frac{8}{n(n+1)} \le \frac{1}{8}F_n(0)^2.$$
Since $c \ge 1$, \eqref{eq:ind} yields
$$u_{n+1}(J) \le F_n(w)-\frac{1}{8}F_n(w)^2 \le F_{n+1}(w),$$
completing the induction.

Now fix $n \ge 8$ and take $\delta = 1/n$, which is at most $1/8$.
Since the interval $[1,3/2]$ has length $1/2$, the bound just proved gives
\[
 q_{n,1/n}([1,3/2]) \le
 \left(1+\frac{2}{n}\right)^n\frac{4}{\log(1+n/2)}
 \le \frac{4e^2}{\log(1+n/2)}.
\]
Here we used $1+2/n \le e^{2/n}$. This proves \eqref{eq:survival}.
\end{proof}

\section{From a tree to a set of small measure}\label{sec:small}

Let us go back to the problem of finding a set $H$ of small
measure intersecting $g(V)$ for all the maps $g$ in a given
family. As in the introduction we will fix a point $x_\sigma$ in
each piece $V_\sigma$ of generation $n$. Given $g$, put
$y_\sigma = g(x_\sigma)$. We want at least one of the $y_\sigma$'s
to belong to $H$.

What will we know about the $y_\sigma$'s? At each vertex $v$
of length less than $n$, those corresponding to the left child
will be close to a number $u_v$, and those corresponding to the
right child close to $u_v+d_vt_v$. We will know $d_v > 0$ before
choosing $H$, but both $u_v$ and $t_v \in [1,3/2]$ may depend on
$g$. Furthermore $t_v$ may change at each step, while to use
Lemma~\ref{lem:survival} we need a single slope along the path.

\begin{figure}[ht]
\centering
\begin{tikzpicture}[font=\footnotesize,level distance=9mm,
  level 1/.style={sibling distance=38mm},
  level 2/.style={sibling distance=19mm}]
  \node {$t_\varnothing$}
    child {node {$t_0$} child {node {$t_{00}$}} child {node {$t_{01}$}}}
    child {node {$t_1$} child {node {$t_{10}$}} child {node {$t_{11}$}}};
\end{tikzpicture}
\caption{Ordered slopes at the internal vertices of a tree of depth
three. From left to right,
$t_{00}\le t_0\le t_{01}\le t_\varnothing\le t_{10}\le t_1\le t_{11}$.}
\label{fig:ordered}
\end{figure}
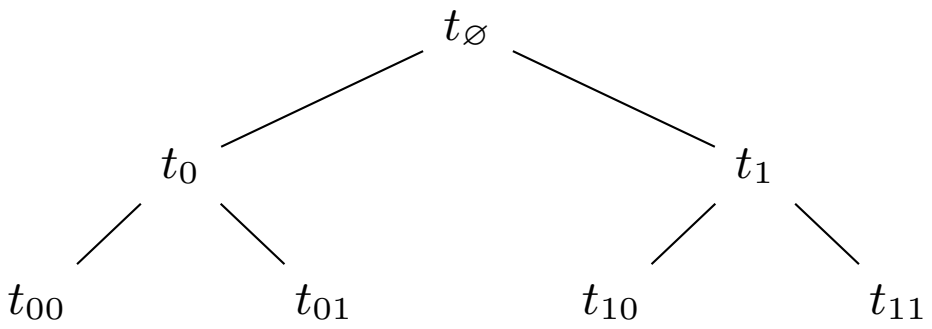

Suppose for instance that we go to the left at the first step and
to the right at the second one. We have used $L_{t_\varnothing}$
and $R_{t_0}$, respectively. Which $t$'s can we use in place of
both slopes? By \eqref{eq:nested}, if $t_0 \le t_\varnothing$,
\[
       L_{t_\varnothing} \subseteq L_t
       \quad\text{and}\quad R_{t_0} \subseteq R_t
       \qquad\text{for all }t \in [t_0,t_\varnothing].
\]
Thus we would like to have $t_0 \le t_{01} \le t_\varnothing$,
so that the slope at the next vertex works for both preceding
steps (Figure~\ref{fig:ordered}).

Write $v \preceq w$ if the word $w$ starts with $v$. We say
that the slopes $t_v \in [1,3/2]$ are \emph{ordered} if for every
pair of internal vertices $v,w$ we have
\begin{equation}\label{eq:ordered}
      v0 \preceq w\ \Longrightarrow \ t_w \le t_v,\qquad
      v1 \preceq w\ \Longrightarrow \ t_w \ge t_v .
\end{equation}
Observe that comparing the slopes at each vertex with those at
its two children alone would give $t_0 \le t_\varnothing$ and
$t_0 \le t_{01}$, but would say nothing about $t_{01}$ and
$t_\varnothing$.

\begin{lemma}\label{lem:finite}
Let $n\ge8$, let $D\subset\R$ be a compact interval and let $d_v>0$
be given at each internal vertex of the binary tree of depth $n$.
There is a compact set $H\subset D$ with
\begin{equation}\label{eq:Hsize}
                    |H|\le \frac{4e^2|D|}{\log(1+n/2)}
\end{equation}
having the following property. Assign a number $y_\sigma\in D$
to each leaf $\sigma\in\tree^n$. Suppose there are ordered
slopes $t_v\in[1,3/2]$ and numbers $u_v\in\R$ such that for every
internal vertex $v$, each $i\in\{0,1\}$ and every leaf $\sigma$
with $vi\preceq\sigma$ we have
\begin{equation}\label{eq:geometry}
 \left|\frac{y_\sigma-u_v}{d_v}-i t_v\right|\le\frac1n .
\end{equation}
Then $y_\sigma\in H$ for at least one leaf $\sigma$.
\end{lemma}

Note that only $D$, $n$ and the distances $d_v$ enter the
choice of $H$. Having chosen $H$ we may take any $u_v$, $t_v$
and $y_\sigma$ as in the lemma. In \eqref{eq:geometry} we allow
an error of $d_v/n$ about $u_v$ for the values below $v0$, and
the same error about $u_v+d_vt_v$ for those below $v1$.

\begin{proof}
For each internal vertex $v$ choose $s_v \in \T$ uniformly and
independently of the others. For every $y \in \R$ put
\[
             r_v(y) = \frac{y}{d_v}+s_v \pmod 2 .
\]
Use the $r_v(y)$'s in place of the $r_v$'s of
Section~\ref{sec:tree} and take $\delta = 1/n$. We put $y \in D$
in $H$ if there is a path which passes at some $t \in [1,3/2]$.

Recall that the set of $(r_v)_v$ for which there is such a path
is compact. Its preimage under the continuous map
\[
 D \times \T^{2^n-1} \to \T^{2^n-1},\qquad
       (y,(s_v)_v) \mapsto (r_v(y))_v
\]
is closed in the compact space $D \times \T^{2^n-1}$ and hence
compact. In particular, for each choice of
the $s_v$'s the section $H$ is compact. On the other hand, for
fixed $y$ the $r_v(y)$'s are independent and uniformly distributed
on $\T$. Hence by Fubini's theorem and Lemma~\ref{lem:survival},
\[
  \mathbb E |H| = \int_D \mathbb P(y \in H)\,dy
                = |D| q_{n,1/n}([1,3/2])
                \le \frac{4e^2 |D|}{\log(1+n/2)} .
\]
Take a choice of the $s_v$'s for which \eqref{eq:Hsize} holds.

Let us see that \emph{every} choice gives the other property of
$H$. We are now given the $y_\sigma$'s, $u_v$'s and $t_v$'s.
Starting at the root, at each $v$ we go to $v0$ if
$r_v(u_v) \in L_{t_v}$, and to $v1$ otherwise. In the second
case $r_v(u_v)+t_v \in R_{t_v}$ by \eqref{eq:step}.

Denote by $\sigma$ the word of length $n$ we have obtained, and
by $w$ its prefix of length $n-1$. Let us check that $t = t_w$
works for $y_\sigma$. At every earlier step from $v$ to $vi$
we have $vi \preceq w$, so \eqref{eq:ordered} compares $t_w$
with $t_v$. By our rule for choosing the path
and \eqref{eq:nested}, we obtain
\begin{align*}
 v0 \preceq \sigma &\ \Longrightarrow \
      t \le t_v \quad\text{and}\quad r_v(u_v) \in L_{t_v} \subseteq L_t,\\
 v1 \preceq \sigma &\ \Longrightarrow \
      t \ge t_v \quad\text{and}\quad r_v(u_v)+t_v \in R_{t_v} \subseteq R_t.
\end{align*}
At the last step $v = w$ we have $t = t_v$. Note that in the
second line we keep $r_v(u_v)+t_v$ fixed and enlarge only the
arc, from $R_{t_v}$ to $R_t$. Now if $vi \preceq \sigma$,
by \eqref{eq:geometry} we have
\[
 \operatorname{dist}_{\T}\big(r_v(y_\sigma),r_v(u_v)+i t_v\big)
 \le \left|\frac{y_\sigma-u_v}{d_v}-i t_v\right| \le \frac1n .
\]
Thus the path to $\sigma$ passes at $t$, i.e., $y_\sigma \in H$.
\end{proof}

\subsection*{Smooth functions}
We equip $C^1(I)$ with the norm
$\|g\|_{C^1(I)} = \|g\|_\infty+\|g'\|_\infty$.

\begin{lemma}\label{lem:small}
Let $I$ be a compact interval, $S\subset I$ a nonempty compact perfect
set, and $\F\subset C^1(I)$ a compact family with
$1\le g'\le3/2$ on $I$ for every $g\in\F$. For every nonempty relatively
open $V\subset S$ and every $\varepsilon>0$, there is an open set
$G\subset\R$ with $|G|<\varepsilon$ intersecting $g(V)$ for every $g\in\F$.
\end{lemma}

\begin{proof}
We would like to use Lemma~\ref{lem:finite} with all the
$t_v$'s equal. Fix $p \in V$. For a given $g \in \F$ we will
take $t_v = g'(p)$ at every step. How should we choose the pairs
$a_v < b_v$ in $V$, independently of $g$, for this to work?

Suppose for instance that we go to the right at a pair $a < b$
and that we end up at $x$. In \eqref{eq:geometry} we have to
estimate
\[
 \frac{g(x)-g(a)}{b-a}-g'(p)
     = \frac{g(x)-g(b)}{b-a}
            +\left(\frac{g(b)-g(a)}{b-a}-g'(p)\right).
\]
For the first term it will suffice to take $x$ sufficiently
close to $b$ compared to $b-a$. For the second one, we want
to choose a neighbourhood of $p$ in which \emph{any} two
points $a < b$ of $I$ will do for \emph{every} $g \in \F$.

If $\F = \varnothing$ take $G = \varnothing$. Otherwise fix a
compact interval $D$ containing $g(I)$ for all $g \in \F$, which
we can do since $\F$ is bounded in $C^1(I)$. Take an integer $n \ge 8$ and
$\eta$ such that
\[
          \frac{4e^2|D|}{\log(1+n/2)} < \varepsilon,
             \qquad \eta = \frac1{3n}.
\]
Since $g \mapsto g'$ is continuous from $C^1(I)$ to $C(I)$,
the set of derivatives is compact in the uniform norm. Thus
we can cover it by finitely many balls of radius $\eta/3$
centred at derivatives $h_1,\ldots,h_\ell$. It suffices to
consider these finitely many functions when choosing the
neighbourhood of $p$. Indeed, by continuity take an open
interval $U$ about $p$ so small that
\[
 |h_j(z)-h_j(p)| < \eta/3\quad\text{for }z \in I \cap U
                  \text{ and }1 \le j \le \ell.
\]
Given $g \in \F$ take $j$ with
$\|g'-h_j\|_\infty = \sup_{z \in I}|g'(z)-h_j(z)| < \eta/3$.
For all $z \in I \cap U$ we have
\[
 |g'(z)-g'(p)| \le 2\|g'-h_j\|_\infty+|h_j(z)-h_j(p)| < \eta.
\]
Hence by the mean value theorem
\[
      \left|\frac{g(b)-g(a)}{b-a}-g'(p)\right| \le \eta
             \quad\text{for all }a,b \in I \cap U\text{ with }a < b.
\]

We now choose the distances to which we will apply
Lemma~\ref{lem:finite}. Let $V_\varnothing = V \cap U$.
Suppose we have chosen $V_v$, nonempty and relatively open in $S$.
Since $S$ has no isolated points, we can take two points
$a_v < b_v$ in $V_v$. Put $d_v = b_v-a_v$ and let
\[
  V_{vi} = \{x \in V_v: |x-(a_v+i d_v)| < \eta d_v\}
                  \quad\text{for each }i \in \{0,1\}.
\]
In particular $a_v \in V_{v0}$ and $b_v \in V_{v1}$. Both pieces
are relatively open in $S$, so we can go on until level $n$.
Choose $x_\sigma \in V_\sigma$ for each word $\sigma$ of length $n$.
Whenever $vi \preceq \sigma$, we have $x_\sigma \in V_{vi}$, whence
\[
                    |x_\sigma-(a_v+i d_v)| < \eta d_v .
\]

With $D$ and these $d_v$'s, Lemma~\ref{lem:finite} gives us
a compact set $H$ of measure less than $\varepsilon$, by
\eqref{eq:Hsize} and the choice of $n$. For $g \in \F$ take
\[
 y_\sigma = g(x_\sigma),\qquad u_v = g(a_v),\qquad t_v = t = g'(p)
\]
for all leaves $\sigma$ and internal vertices $v$. We can now
estimate the two terms above. Since $g$ is $\frac32$-Lipschitz,
whenever $vi \preceq \sigma$ we get
\begin{align*}
\left|\frac{g(x_\sigma)-g(a_v)}{d_v}-it\right|
&\le \frac{|g(x_\sigma)-g(a_v+i d_v)|}{d_v}
+i\left|\frac{g(b_v)-g(a_v)}{d_v}-t\right|\\
&\le \frac{3}{2}\eta+\eta = \frac{5}{6n} < \frac{1}{n}.
\end{align*}
Thus \eqref{eq:geometry} holds, and we have equality in both
inequalities in \eqref{eq:ordered}, as all the slopes are the
same. Hence by Lemma~\ref{lem:finite} there is a $\sigma$,
depending on $g$, with $g(x_\sigma) \in H$. Since $x_\sigma \in V$,
$H$ intersects $g(V)$ for every $g \in \F$. It suffices to
take an open set $G \supset H$ of measure less
than $\varepsilon$, which we can do by outer regularity.
\end{proof}

\subsection*{Convex functions}
We will use that for a convex function $g$ on an interval $I$
the slope of a secant is nondecreasing in each endpoint. In
particular, for $a,b,c,d \in I$ with $a < b \le c < d$,
\begin{equation}\label{eq:secants}
             \frac{g(b)-g(a)}{b-a} \le \frac{g(d)-g(c)}{d-c}.
\end{equation}

\begin{lemma}\label{lem:convex-small}
Let $I$ be a compact interval, $S\subset I$ a nonempty compact
perfect set and $m>0$. Let $\F$ consist of all convex functions
$g$ on $I$ with $\|g\|_\infty\le m$ and
\begin{equation}\label{eq:bounds}
             1\le\frac{g(z)-g(x)}{z-x}\le3/2
             \qquad\text{for all }x,z\in I\text{ with }x<z.
\end{equation}
For every nonempty relatively open $V\subset S$ and every
$\varepsilon>0$ there is an open set $G\subset\R$ with
$|G|<\varepsilon$ intersecting $g(V)$ for every $g\in\F$.
\end{lemma}

\begin{proof}
This time we take for $t_v$ the slope of $g$ on $[a_v,b_v]$.
Can we use the same tree of relatively open subsets of $V$ as
in Lemma~\ref{lem:small}? There we allowed points on both sides
of $a_v$ in the left child. If we were to choose the next pair just
to the right of $a_v$, its secant would be over a subinterval
of $[a_v,b_v]$. In general we could not compare the two slopes.

To deduce \eqref{eq:ordered} from \eqref{eq:secants} we will
keep only the part of the first neighbourhood to the left of
$a_v$, and the part of the second one to the right of $b_v$.
Every later pair in either subtree will then lie on the
required side of $[a_v,b_v]$.

Take $D = [-m,m]$, an integer $n \ge 8$ so large that the right hand side of
\eqref{eq:Hsize} is less than $\varepsilon$, and $\eta = 1/(3n)$.
As before we start with $V_\varnothing = V$ and choose one pair
$a_v < b_v$ in each piece $V_v$ before the last level. How do we
choose it so that we still have points of $V_v$ within
$\eta(b_v-a_v)$ of $a_v$ on its left and of $b_v$ on its right?
For instance, if $V = S$ we cannot take the extreme points of $S$
for the first pair.

Given $V_v$ nonempty and relatively open in $S$, take any two
points $x < z$ of $V_v$ and put $r = \eta(z-x)/4$. As $S$ is perfect,
$V_v$ has no isolated points. We can therefore choose
\[
       u < a_v\text{ in }V_v \cap (x-r,x+r),\qquad
       b_v < u'\text{ in }V_v \cap (z-r,z+r).
\]
Writing $d_v = b_v-a_v$ we have $d_v > z-x-2r > (z-x)/2$, whence
$$\max\{a_v-u,u'-b_v\} < 2r < \eta d_v.$$
Thus the two sets
\[
   V_{v0} = V_v \cap (a_v-\eta d_v,a_v),\qquad
   V_{v1} = V_v \cap (b_v,b_v+\eta d_v)
\]
contain $u$ and $u'$ respectively and are relatively open in $S$
(Figure~\ref{fig:secants}). We can continue to level $n$. Choose
$x_\sigma \in V_\sigma$ for each $\sigma$ of length $n$ and apply
Lemma~\ref{lem:finite} with these $d_v$'s and $D$ to obtain a
compact set $H \subset D$ with $|H| < \varepsilon$.

\begin{figure}[ht]
\centering
\begin{tikzpicture}[x=1cm,y=1cm,font=\small]
  \fill[links!8] (0,.05) rectangle (3.65,1.35);
  \fill[links!8] (8.35,.05) rectangle (12,1.35);
  \draw[gray,densely dashed] (3.65,.05)--(3.65,1.35) (8.35,.05)--(8.35,1.35);
  \draw[gray,->] (-.22,.58)--(12.25,.58);
  \foreach \l/\r/\index in {.62/2.87/{v0},3.65/8.35/{v},9.13/11.38/{v1}}{
    \draw[links,very thick] (\l,.58)--node[midway,above=2pt] {$t_{\index}$} (\r,.58);
    \fill[links] (\l,.58) circle (1.7pt) node[black,below=2pt] {$a_{\index}$};
    \fill[links] (\r,.58) circle (1.7pt) node[black,below=2pt] {$b_{\index}$};
  }
\end{tikzpicture}
\caption{The child secants lie in the shaded intervals, shown
enlarged. Convexity gives $t_{v0}\le t_v\le t_{v1}$. All later
secants on either side stay in the same shaded interval.}
\label{fig:secants}
\end{figure}
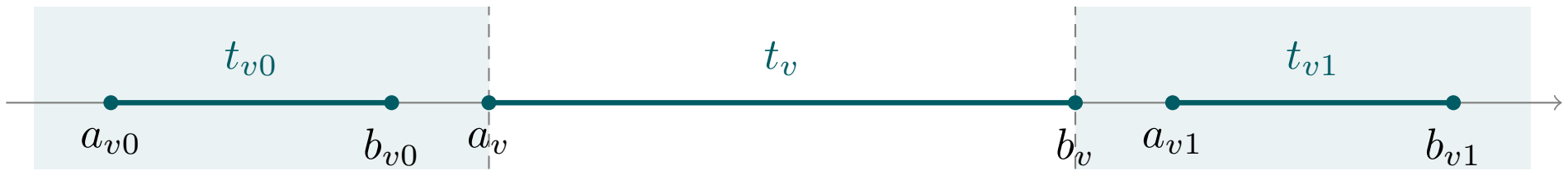

For $g \in \F$ take
\[
  y_\sigma = g(x_\sigma),\qquad u_v = g(a_v),\qquad
  t_v = \frac{g(b_v)-g(a_v)}{d_v}.
\]
For any two internal vertices we have
\[
 \begin{array}{lll}
 v0 \preceq w&\Longrightarrow a_w < b_w < a_v < b_v&\Longrightarrow t_w \le t_v,\\
 v1 \preceq w&\Longrightarrow a_v < b_v < a_w < b_w&\Longrightarrow t_v \le t_w ,
 \end{array}
\]
by \eqref{eq:secants}. This is precisely \eqref{eq:ordered}.
In particular we have the required inequalities for all the
descendants on each side.

Here the secant slope is exact, i.e.,
$u_v+i d_vt_v = g(a_v+i d_v)$ for $i = 0,1$. Consequently for
$vi \preceq \sigma$ we have, by \eqref{eq:bounds},
\[
 \left|\frac{y_\sigma-u_v}{d_v}-i t_v\right|
   = \frac{|g(x_\sigma)-g(a_v+i d_v)|}{d_v}
   \le \frac32\,\frac{|x_\sigma-(a_v+i d_v)|}{d_v}
   \le \frac32\eta = \frac1{2n}.
\]
Thus \eqref{eq:geometry} holds. By Lemma~\ref{lem:finite},
$g(x_\sigma) \in H$ for some leaf $\sigma$. Since $|H| < \varepsilon$,
outer regularity of Lebesgue measure gives an open set
$G \supset H$ with $|G| < \varepsilon$.
\end{proof}

\section{A single null set}\label{sec:null}

In Lemmas~\ref{lem:small} and~\ref{lem:convex-small} we found
open sets of arbitrarily small measure intersecting $g(V)$ for
all $g$ in a given family. How can we find a single compact null
set intersecting $g(S)$ for all these maps? We will use the fact
that we can carry out the construction in \emph{every} nonempty
relatively open subset $V$ of $S$.

We state the lemma for maps from a compact metric space $S$ into
$\R^m$, where $m$ is a positive integer. We take Lebesgue measure
in $\R^m$. In our applications on the line, $S \subset \R$ and
$m = 1$. In Section~\ref{sec:higher} we will have $S \subset \R^d$
and $m = d$.

\begin{lemma}\label{lem:compact}
Let $S$ be a nonempty compact metric space without isolated points
and let $\F\subset C(S,\R^m)$ be compact in the uniform norm.
Suppose that for every nonempty relatively open set $V\subseteq S$
and every $\varepsilon>0$ there is an open set $G\subset\R^m$ such that
\[
     |G|<\varepsilon\qquad\text{and}\qquad
     G\cap g(V)\ne\varnothing\quad\text{for all }g\in\F.
\]
Then there is a compact null set $C\subset\R^m$ such that
$g^{-1}(C)$ contains a Cantor subset of $S$ for every $g\in\F$.
\end{lemma}

Fix $V$ and $G$ as in the hypothesis of Lemma~\ref{lem:compact}.
Given $g \in \F$, choose $x \in V$ with $g(x) \in G$. Since $g$ is
continuous and $G$ is open, we still have $h(z) \in G$ if $h \in \F$
is sufficiently close to $g$ in the uniform norm and $z \in S$
is sufficiently close to $x$. This is why we keep track
of pairs consisting of a family of maps and a piece of $S$.
For each $g \in \F$ we will keep two smaller pieces with disjoint
closures inside every piece already chosen for $g$. In this
way we will obtain a Cantor set of preimages.

\begin{proof}
If $\F = \varnothing$, take $C = \varnothing$. Otherwise we construct
finite collections $\mathcal R_j$ of pairs $(\A,V)$, where
$\A$ is a nonempty compact subset of $\F$ and $V$ is a nonempty
relatively open subset of $S$. Neighbourhoods and closures in $S$
are taken in the relative topology. We start with
$\mathcal R_0 = \{(\F,S)\}$.

Let $j \ge 1$ and suppose that $\mathcal R_{j-1}$ consists of $k$
pairs. Fix one of them, say $(\A,V)$. Since $V$ is relatively
open in $S$ and $S$ has no isolated points, we can choose two
distinct points in $V$. Take open balls $V_0,V_1$ in $S$ about
these points, small enough to have diameter at most $2^{-j}$
and disjoint closures contained in $V$.

We will choose two open sets in $\R^m$ for each of the $k$
pairs. We want the union of all $2k$ sets to have measure at
most $2^{-j}$. Since each $V_i$ is nonempty and open relative
to $S$, we can apply the hypothesis of the lemma to $V_i$ with
$\varepsilon = 2^{-j}/(2k)$. Thus for each $i \in \{0,1\}$ we
obtain an open set $G_i \subset \R^m$ such that
\[
      |G_i| < \frac{2^{-j}}{2k}\qquad\text{and}\qquad
      G_i \cap g(V_i) \ne \varnothing\quad\text{for all }g \in \F.
\]
In particular, we have chosen $G_i$ before choosing $g \in \A$.

Fix $i \in \{0,1\}$. Given $g \in \A$, take $x \in V_i$ with
$g(x) \in G_i$. Since $G_i$ is open in $\R^m$, we can choose
$\rho > 0$ such that $B(g(x),2\rho) \subset G_i$.
By continuity of $g$, $V_i \cap g^{-1}\bigl(B(g(x),\rho)\bigr)$
is open relative to $S$ and contains $x$. We can therefore
choose an open ball $V'$ in $S$ centred at $x$ whose closure
is contained in this intersection. Thus
\[
       \overline{V'} \subset V_i,\qquad
       g(\overline{V'}) \subset B(g(x),\rho).
\]
Put $\A' = \{h \in \A:\|h-g\|_\infty \le \rho\}$. For every $h \in \A'$
and $z \in \overline{V'}$ we have
\[
 |h(z)-g(x)| \le \|h-g\|_\infty+|g(z)-g(x)| < 2\rho.
\]
It follows that
\[
       \bigcup_{h \in \A'}h(\overline{V'}) \subset B(g(x),2\rho)
                                      \subset G_i.
\]

Both $\A'$ and $V'$ depend on $g$. The set $\A'$ is compact,
since it is closed in $\A$, and $g$ is in its relative interior
in $\A$. These interiors cover $\A$
as $g$ runs through $\A$. By compactness we can keep finitely
many pairs $(\A',V')$ whose first components cover $\A$.
We call these pairs the children of $(\A,V)$ associated with
$V_i$. We do this separately for $V_0$ and $V_1$. Thus for
every $g \in \A$ and each $i \in \{0,1\}$ there is a child
$(\A',V')$ with $g \in \A'$ and $\overline{V'} \subset V_i$.
The collection of all the children of all the pairs in
$\mathcal R_{j-1}$ is $\mathcal R_j$.

Let us see how much of $\R^m$ we have used at the $j$th step.
To each $(\A,V) \in \mathcal R_j$ associate the set
\[
 E(\A,V) = \bigcup_{g \in \A}g(\overline V)
         = \{g(x): g \in \A,\ x \in \overline V\}.
\]
Even though we are taking a possibly uncountable union, this is
a compact set. Indeed, it is the image of $\A \times \overline V$
under the continuous map $(g,x) \mapsto g(x)$. Put
\[
 C_j = \bigcup_{(\A,V) \in \mathcal R_j} E(\A,V)
            \qquad\text{for } j \ge 0.
\]
These are finite unions of compact sets. Moreover if $(\A',V')$
is a child of $(\A,V)$ corresponding to $V_i$, then
\[
              E(\A',V') \subset E(\A,V) \cap G_i .
\]
The first inclusion, in $E(\A,V)$, gives $C_j \subseteq C_{j-1}$
for $j \ge 1$. The second one is useful since we have no estimate
on the number of children of $(\A,V)$. We chose
$G_0$ before taking the finite cover of $\A$, so $G_0$ alone
contains the images from all the children corresponding to $V_0$.
Likewise $G_1$ contains all those corresponding to $V_1$.
So for the $k$ pairs in $\mathcal R_{j-1}$ we used only $2k$
open sets and
\[
                   |C_j| \le 2k\,\frac{2^{-j}}{2k} = 2^{-j}.
\]
It follows that $C = \bigcap_{j \ge 1}C_j$ is a compact null set in
$\R^m$.

Fix $g \in \F$. Which points of $S$ have we mapped into $C$?
Recall that in the finite tree it was enough to follow one
path. Here, starting at $(\A_\varnothing,U_\varnothing) = (\F,S)$,
we can keep a whole tree for $g$. Indeed, if $(\A_v,U_v)$ has
already been chosen and $g \in \A_v$, we have two covers of
$\A_v$, one for each of the balls we took in $U_v$. For each
$i \in \{0,1\}$ choose a child $(\A_{vi},U_{vi})$ from the $i$th
cover with $g \in \A_{vi}$. We have
\[
   \overline{U_{v0}} \cup \overline{U_{v1}} \subset U_v,\qquad
   \overline{U_{v0}} \cap \overline{U_{v1}} = \varnothing.
\]
Thus to each $\omega \in \tree^\N$ we can associate a point
$x(\omega) \in S$ by
\[
       \{x(\omega)\} = \bigcap_{j \ge 1}\overline{U_{\omega|_j}},
\]
where $\omega|_j$ denotes the first $j$ digits of $\omega$.
Indeed these are nested nonempty compact sets of diameter
at most $2^{-j}$. Moreover for every $j \ge 1$ we chose
$\A_{\omega|_j}$ containing $g$, so that
\[
   g(x(\omega)) \in E(\A_{\omega|_j},U_{\omega|_j}) \subseteq C_j .
\]
This gives $x(\omega) \in g^{-1}(C)$. If $\omega$ and $\omega'$
agree up to the $j$th digit, both points belong to the same
closed set of diameter at most $2^{-j}$. At the first digit where the sequences differ,
the two points belong to disjoint closed sets. Hence the map $\omega \mapsto x(\omega)$ is continuous
and one-to-one. By compactness of $\tree^\N$ it is a homeomorphism
onto its image, which is the Cantor set we wanted.
\end{proof}

\subsection*{Prescribed compact families}
Let us apply Lemma~\ref{lem:compact} on the line. For one $f$
we would look for a small interval $I$ on which $f'$ is close
to a nonzero constant $c$. Given a family $\F$, why should a
finite number of choices of $I$ and $c$ suffice? The point is
that if $1 < f'/c < 3/2$ on a compact interval $I$, then the
same inequalities hold for all functions in a neighbourhood of
$f$ in $C^1(J)$.

\begin{proposition}[Compact $C^1$ families]\label{prop:compact-C1}
Let $J\subseteq\R$ be an open interval, let $A\subseteq J$ be
uncountable and analytic, and let $\F\subset C^1(J)$ be a
nonempty family of real-valued functions, compact for the topology of
uniform convergence of functions and first derivatives on compact
subintervals. Suppose that
$$\{x \in A:f'(x) \ne 0\}\text{ is uncountable for every }f \in \F.$$
There is a compact null set $N \subset \R$ such that, for every
$f \in \F$ and $y \in [0,1]$, there is a Cantor set $T \subset A$ with
$f|_T$ injective and $y-f(T) \subset N$. In particular,
$$[0,1] \subset f(A)+N\quad\text{for all }f \in \F.$$
If $\F$ is a countable union of compact families satisfying these
hypotheses, there is a null $F_\sigma$ set $B\subset\R$ for which the same
Cantor-set conclusion holds for every $f \in \F$ and $y \in \R$.
\end{proposition}

\begin{proof}
Fix $f_0 \in \F$. We want a compact interval $I \subset J$
and a nonzero rational $c$ such that
\[
 A \cap \operatorname{int}I\text{ is uncountable}, \qquad
         1 < \frac{f'_0(x)}{c} < \frac32\quad\text{for all }x \in I.
\]
For each $p \in A$ with $f'_0(p) \ne 0$ choose $c$ rational,
of the same sign as $f'_0(p)$, with
\[
        \tfrac23|f'_0(p)| < |c| < |f'_0(p)|.
\]
Then $1 < f'_0(p)/c < 3/2$. By continuity of $f'_0$ we can take
a compact interval $I \subset J$ with rational endpoints and
$p \in \operatorname{int}I$ on which these strict inequalities
still hold. Since we have only countably many pairs $(I,c)$ and
the interiors of the intervals cover the uncountable set
$\{p \in A:f'_0(p) \ne 0\}$, at least one pair has both properties.
Fix such a pair. As $A \cap \operatorname{int}I$ is analytic,
by Souslin's perfect set theorem for analytic sets
\cite[Theorem~29.1]{Kechris} we can take a Cantor set
$S \subset A \cap \operatorname{int}I$.

Let us see which other $f$'s allow us to use the same $I$,
$c$ and $S$. Put
\[
 a = \min_{x \in I}\min\left\{\frac{f'_0(x)}c-1,
                               \frac32-\frac{f'_0(x)}c\right\} > 0,
\]
where we used compactness of $I$ and continuity of $f'_0$.
Take the closed neighbourhood
\[
       \F_0 = \{ f \in \F : \sup_I |f'-f'_0| \le a|c|\}
\]
of $f_0$ in $\F$. For $f \in \F_0$ we have $|f'/c-f'_0/c| \le a$
on $I$. So, for every $y \in [0,1]$,
\[
  1 \le \left(\frac{f-y}c\right)'(x) = \frac{f'(x)}c \le \frac32
                                \qquad\text{for all } x \in I.
\]
The map $(f,y) \mapsto (f-y)/c$ from $\F_0 \times [0,1]$ into
$C^1(I)$ is continuous, so its image is compact. Restricting
the functions to $S$ gives a compact family in $C(S,\R)$.
For every nonempty relatively open subset of $S$ and every
$\varepsilon > 0$, Lemma~\ref{lem:small} gives the open set needed
in Lemma~\ref{lem:compact}. Applying the latter with $m = 1$ we
obtain a compact null set $C_0$ such that, given $f \in \F_0$ and
$y \in [0,1]$, there is a Cantor set $T \subset S$ for which
\[
         \frac{f(T)-y}{c} \subset C_0,\qquad\text{i.e.,}\qquad
                           y-f(T) \subset -cC_0.
\]
Also $f$ is one-to-one on $T$, since $f'/c \ge 1$ implies that
$f$ is strictly monotone on $I$.

The relative interiors of the neighbourhoods $\F_0$ cover $\F$.
Take a finite subcover and let $N$ be the union of the corresponding
sets $-cC_0$. For any prescribed compact interval of values of $y$
we can likewise use a compact null set. Indeed, cover the interval
by finitely many $k+[0,1]$, $k \in \Z$, and take the union of the
corresponding $k+N$.

For the last assertion apply what we have just proved to each
$\F_j$ in the union $\F = \bigcup_j\F_j$. If $N_j$ is the compact
null set obtained for $\F_j$, take
\[
                   B = \bigcup_{j}\bigcup_{k \in \Z}(N_j+k).
\]
Indeed, given $y \in \R$ we can apply the first assertion to $y-k$
for an integer $k$ such that $y-k \in [0,1]$.
\end{proof}

For instance, suppose that $\Omega$ is a compact space and
\[
    (\omega,x) \in \Omega \times J\longmapsto
                 (f_\omega(x),f_\omega'(x))
\]
is continuous. Then $\{f_\omega:\omega \in \Omega\}$ has the required
compactness. Note that we do not need a bound on the dimension of
$\Omega$, or a H\"older condition on the derivatives.

As a consequence of Lemma~\ref{lem:compact}, we obtain the
following uniform local avoidance result.

\begin{corollary}[Uniform local avoidance]\label{cor:uniform-local}
Let $K$ be a nonempty compact metric space, let $m$ be a positive
integer and let $\F\subset C(K,\R^m)$ be nonempty and compact in
the uniform norm.
Suppose that for every nonempty relatively open $U \subseteq K$ there
is a measurable set in $\R^m$ of positive Lebesgue measure containing
no set $x+t f(U)$ with $f \in \F$, $x \in \R^m$ and real $t \ne 0$.
Then there is a compact null set $N \subset \R^m$ such that,
for every $f \in \F$ and $y \in [0,1]^m$, there is a Cantor set $T \subset K$
with $y-f(T) \subset N$. In particular,
$$[0,1]^m \subset f(K)+N\quad\text{for all }f \in \F,$$
and hence $f(K)+N+\Z^m = \R^m$ for every $f \in \F$.
For a countable union of compact families satisfying the hypothesis,
one null $F_\sigma$ set in $\R^m$ gives the same Cantor-set
conclusion for the whole family and every $y\in\R^m$.
\end{corollary}

\begin{proof}
Note first that $K$ has no isolated points. Indeed, if $p$ were
one, we could take $U = \{p\}$. As $\F$ is nonempty, we would have
a set of positive measure containing no translate of a singleton.

Fix $U$ nonempty and relatively open in $K$, and $\varepsilon > 0$.
We want to apply Lemma~\ref{lem:compact} to the functions
$z \mapsto y-f(z)$ for $y \in [0,1]^m$ and $f \in \F$. So we are
looking for an open set $G$ of measure less than $\varepsilon$
intersecting every $y-f(U)$. We will obtain a little more.
The same $G$ will intersect
\[
             x+t f(U)\quad\text{for all }x \in \R^m,\quad
                      t \in \R \setminus \{0\}\text{ and }f \in \F.
\]

Let $E$ be a measurable set of positive measure containing none
of these copies. Then $\R^m \setminus E$ intersects all of them,
but we have no bound on its measure. Let us first consider the
copies contained in $Q_n = [-n,n]^m$, for a fixed integer $n \ge 1$.
By translating and dilating $E$ we can cover as much of $Q_n$
as we want, still without containing any copy.

Indeed, take a density point $a$ of $E$ by the Lebesgue density
theorem. Writing $Q_r = [-r,r]^m$ for $r > 0$, we have
\[
          \frac{|(a+Q_r) \setminus E|}{|Q_r|} \to 0
                         \qquad\text{as }r\downarrow0.
\]
Choose $r_n > 0$ so that this quotient is less than
$\varepsilon 2^{-n-2}/|Q_n|$. The map $z \mapsto n(z-a)/r_n$
takes $a+Q_{r_n}$ onto $Q_n$. Thus, taking $E_n = \frac n{r_n}(E-a)$,
we get
\[
 |Q_n \setminus E_n|
   = |Q_n|\,\frac{|(a+Q_{r_n}) \setminus E|}{|Q_{r_n}|}
   < \varepsilon 2^{-n-2}.
\]
If $x+t f(U) \subseteq Q_n$ were disjoint from $Q_n \setminus E_n$,
it would be contained in $E_n$. Applying the inverse map
$z \mapsto a+(r_n/n)z$ we would get
\[
      \left(a+\frac{r_n}n x\right)+\frac{r_n t}n f(U) \subseteq E.
\]
Since $r_n t/n \ne 0$, this contradicts our choice of $E$. Thus
there is a $u \in U$ with $x+t f(u) \in Q_n \setminus E_n$.

No fixed $Q_n$ contains all the copies. Take
\[
 H = \bigcup_{n \ge 1}(Q_n \setminus E_n).
\]
Given $x \in \R^m$, $t \ne 0$ and $f \in \F$, the set $x+t f(K)$ is
compact, so we can choose $n$ with
\[
               x+t f(U) \subseteq x+t f(K) \subseteq Q_n.
\]
We have just seen that $x+t f(U)$ intersects $Q_n \setminus E_n$
and hence $H$. The choice of $n$ depends on the copy, whereas
$H$ is the same for all of them. Moreover
\[
          |H| \le \sum_{n \ge 1}|Q_n \setminus E_n|
               \le \varepsilon\sum_{n \ge 1}2^{-n-2} = \varepsilon/4.
\]
By outer regularity take an open set $G \supset H$ of measure less
than $\varepsilon$. In particular, taking $x = y$ and $t = -1$, we
have that $G$ intersects $y-f(U)$ for every $y \in [0,1]^m$ and
$f \in \F$.

We can do this for every $U$ and $\varepsilon$ as above. Since
the map
\[
 [0,1]^m \times \F \longrightarrow C(K,\R^m),\qquad
 (y,f)\longmapsto \big(z \mapsto y-f(z)\big)
\]
is continuous, its image is compact. Lemma~\ref{lem:compact}
with $S = K$ gives a compact null set $N \subset \R^m$ such that
for each $(y,f)$ there is a Cantor set $T \subset K$ with
$y-f(T) \subset N$.

Finally, for $y \in \R^m$ write $y = y_0+k$ with $y_0 \in [0,1]^m$
and $k \in \Z^m$. The Cantor set obtained for $y_0$ and $f$ gives
$y-f(T) \subset N+k$. Hence $f(K)+N+\Z^m = \R^m$. For a countable
union $\bigcup_j\F_j$ let $N_j$ be the compact null set for
$\F_j$. Taking $\bigcup_j\bigcup_{k \in \Z^m}(N_j+k)$ gives a
null $F_\sigma$ set which works for all $f \in \bigcup_j\F_j$
and all $y \in \R^m$.
\end{proof}

In particular, to prove the full measure version of the Erd\H{o}s
similarity conjecture for a nonempty compact set $K \subset \R$,
it suffices to show that no nonempty relatively open subset
of $K$ is measure universal. The set of positive measure may
depend on the relatively open subset.

\begin{corollary}[From local avoidance to full measure avoidance]\label{cor:local-affine}
Let $K\subset\R$ be nonempty and compact. Suppose that for every
nonempty relatively open set $U\subseteq K$ there is a measurable
set $E_U\subset\R$ of positive measure containing no affine copy
of $U$. Then there is a $G_\delta$ set $E\subset\R$ of full measure
containing no affine copy of $K$. In fact, we can choose $E$ so that
$(x+tK)\setminus E$ contains a Cantor set for every $x\in\R$ and
every $t\in\R\setminus\{0\}$.
\end{corollary}

\begin{proof}
We want $x+tT$ to lie in a null set, so in
Corollary~\ref{cor:uniform-local} we take $y = x$ and
$f_t(z) = -tz$ for $z \in K$ and $t \in \R \setminus \{0\}$. We
can allow all these $t$'s by using, for each integer $n \ge 1$,
the family
\[
       \F_n = \{f_t : t \in \R,\ 1/n \le |t| \le n\}.
\]
Indeed $\F_n$ is compact in $C(K,\R)$, since the set of parameters
is compact and $\|f_t-f_s\|_\infty = |t-s|\max_{z \in K}|z|$.

Given $U$ as in the statement we can use the same $E_U$ for
every $\F_n$, since for $a \in \R$ and $b \ne 0$ the set
$a+b f_t(U) = a-btU$ is an affine copy of $U$. By the last assertion
of Corollary~\ref{cor:uniform-local} applied to $\bigcup_{n \ge 1}\F_n$,
there is a null $F_\sigma$ set $B$ such that for every $x \in \R$
and every $t \ne 0$ there is a Cantor set $T \subset K$ with
\[
                     x+tT = x-f_t(T) \subset B .
\]
Thus $E = \R \setminus B$ is a $G_\delta$ set of full measure, and
$(x+tK) \setminus E$ contains the Cantor set $x+tT$ since $t \ne 0$.
\end{proof}

\subsection*{Proofs of the main results}

We return to the case of an uncountable analytic set $A \subset \R$
and real-valued functions. In the proofs of
Theorems~\ref{thm:smooth} and~\ref{thm:convex} we apply
Lemma~\ref{lem:compact} with range $\R$. The integer $m$ below
indexes the families of functions.

\recalltheorem{thm:smooth}{\smoothstatement}
\begin{proof}
Fix for the moment a compact interval $I \subset \R$ with
rational endpoints, $|I| \le 1$ and $A \cap \operatorname{int}I$
uncountable. We will use only one Cantor set
\[
                     S_I \subset A \cap \operatorname{int}I
\]
for all the functions we consider on $I$. Such a set exists by
Souslin's perfect set theorem for analytic sets
\cite[Theorem~29.1]{Kechris}, since $A$ is analytic and
$\operatorname{int}I$ is open.

We want to apply Lemma~\ref{lem:small}. How do we get compact
families if we are not given the exponent $\alpha$ or a bound
on the H\"older constant? For $m \in \N$, $m \ge 1$, let
$\F_{I,m}$ consist of all $g \in C^1(I)$ for which
\[
 \|g\|_\infty \le m,\qquad 1 \le g' \le 3/2,\qquad
 |g'(x)-g'(z)| \le m|x-z|^{1/m}\quad\text{for all }x,z \in I.
\]
We will see below that the exponents $1/m$ suffice, even though
$\alpha$ can be any number in $(0,1]$.

To prove compactness in $C^1(I)$ take a sequence $(g_j)_j$ in
$\F_{I,m}$. By the mean value theorem the $g_j$'s are
$\frac32$-Lipschitz. The $g'_j$'s have a common modulus of
continuity $\omega(r) = mr^{1/m}$ for $r \ge 0$, i.e.,
$\omega(r) \to 0$ as $r\downarrow0$ and
\[
 |g'_j(x)-g'_j(z)| \le \omega(r)
       \quad\text{whenever }x,z \in I,\ |x-z| \le r,\ j \ge 1.
\]
Consider the functions $G_j:I \to \R^2$ given by
$G_j(x) = (g_j(x),g'_j(x))$. With the maximum norm on $\R^2$ we have
\begin{align*}
 \|G_j\|_\infty &\le \max\{m,3/2\},\\
 \|G_j(x)-G_j(z)\|_\infty
 &\le \max\{3|x-z|/2,m|x-z|^{1/m}\}\quad\text{for all }x,z \in I.
\end{align*}
In particular for $\varepsilon > 0$ the choice
$\delta = \min\{2\varepsilon/3,(\varepsilon/m)^m\}$ gives
$\|G_j(x)-G_j(z)\|_\infty < \varepsilon$ for $|x-z| < \delta$
independently of $j$.

Let us recall the Arzel\`a--Ascoli theorem in the form we
use here. From a uniformly bounded equicontinuous sequence of
continuous maps from a compact metric space to a finite-dimensional
normed space we can extract a uniformly convergent subsequence.
Applying it to $(G_j)_j$ gives, along the same subsequence,
$g_j \to g$ and $g'_j \to h$ uniformly on $I$. Moreover, for
$x,z \in I$,
\[
    g(x)-g(z) = \lim_j (g_j(x)-g_j(z))
       = \lim_j\int_z^x g'_j(u)\,du = \int_z^x h(u)\,du .
\]
Thus $g' = h$ since $h$ is continuous. The three bounds pass to
the limit, giving $g \in \F_{I,m}$. This proves compactness in
$C^1(I)$ and hence compactness of the restrictions in $C(S_I,\R)$.

Given a nonempty relatively open set $V \subseteq S_I$,
Lemma~\ref{lem:small} gives open sets of arbitrarily small measure
intersecting $g(V)$ for every $g \in \F_{I,m}$. Applying
Lemma~\ref{lem:compact} to the restrictions to $S_I$ gives a
compact null set $C_{I,m}$ such that
\[
    g(T) \subset C_{I,m}
       \quad\text{for some Cantor set } T \subset S_I
\]
for each $g \in \F_{I,m}$. We take
\[
           C = \bigcup_{I,m}\ \bigcup_{c \in \Q \setminus \{0\}}cC_{I,m}.
\]
This is a null $F_\sigma$ set, since $I$ has rational endpoints
and $m,c$ also range over countable sets.

It remains to see that for each $f$ in the statement we can
find $I,m,c$ as above with $f/c \in \F_{I,m}$. As in the proof of
Proposition~\ref{prop:compact-C1}, take $c$ rational, $c \ne 0$,
and a compact interval $I \subset J$ with rational endpoints
such that
\[
 |I| \le 1,\qquad A \cap \operatorname{int}I\text{ is uncountable},
       \qquad 1 \le f'/c \le 3/2\text{ on }I.
\]
In particular the secant slopes of $f/c$ lie in $[1,3/2]$ by
the mean value theorem. Let $L$ be an $\alpha$-H\"older constant
for $f'/c$ on $I$. Take an integer
\[
               m \ge \max\{1/\alpha,\|f/c\|_{\infty,I},L\}.
\]
For $x,z \in I$ we have $|x-z| \le 1$ and $1/m \le \alpha$, so
\[
   |f'(x)/c-f'(z)/c| \le L|x-z|^\alpha \le m|x-z|^{1/m}.
\]
This gives $f/c \in \F_{I,m}$, as wanted. Hence for some Cantor
set $T \subset S_I$ we have $f(T) \subset cC_{I,m} \subset C$,
and $f$ is one-to-one even on $I$. We will take $C = -B$ in the
proof of Theorem~\ref{thm:main}.
\end{proof}

\recalltheorem[Local convex images]{thm:convex}{\convexstatement}
\begin{proof}
Let us first see which functions we will have to consider in
Lemma~\ref{lem:convex-small}. We allow changes of sign in
both the domain and the range. We also need to control all the
secant slopes on a small interval.

Let $f$ and $U$ be as in the statement and let $F$ be the strictly
monotone convex or concave function on $U$ agreeing with $f$ on
$A \cap U$. We reduce the four possibilities for $F$ to the case
of an increasing convex function. Take $\tau = 1$ if $F$ is convex
and $\tau = -1$ otherwise, so that $\tau F$ is convex. If $\tau F$
is increasing, take $\sigma = 1$. If it is decreasing, take
$\sigma = -1$, reversing the order of the points in the domain.
In either case
\[
          h(z) = \tau F(\sigma z)\qquad\text{for }z \in \sigma U
\]
is convex and strictly increasing on $\sigma U$.

We would like to find a compact interval $I \subset \sigma U$
and a rational $s > 0$ for which $\sigma A \cap \operatorname{int}I$
is uncountable and the secant slopes of $h/s$ on $I$ belong to
$[1,3/2]$. For this we need a point $p \in \sigma A \cap \sigma U$ at which
$h$ is differentiable and such that
\[
      \sigma A \cap (p-r,p+r)\text{ is uncountable for all }r > 0.
\]
We start with the uncountable set $\sigma(A \cap U)$. To ensure
the latter condition, discard the points in every open interval
$J$ with rational endpoints for which
$\sigma A \cap J$ is countable. We have removed at most countably
many points. We can also discard the points where $h$ is not
differentiable. Indeed, with one endpoint fixed the secant slope
of a convex function is nondecreasing in the other endpoint, by
the chord inequality. At an interior point $x$ the slopes are
locally bounded by the slopes to two fixed neighbours. Thus the
one-sided derivatives exist and
\[
     h'_-(x) \le h'_+(x) \le h'_-(z)
            \quad\text{for all }x,z \in \sigma U\text{ with }x < z,
\]
where the last inequality follows from \eqref{eq:secants} by
taking limits. At each point of non-differentiability we can
choose a rational in $(h'_-(x),h'_+(x))$. These rationals are
distinct, which proves the assertion and allows us to choose $p$.

Taking any $x < p$ in $\sigma U$ we have
$h'(p) \ge (h(p)-h(x))/(p-x) > 0$. Fix a rational $s > 0$ such that
$1 < h'(p)/s < 3/2$.
We know that the slopes of secants with one endpoint at $p$
are close to $h'(p)$ when the other endpoint is close to $p$.
We need this also when \emph{neither} endpoint is $p$. This
is where we use convexity again. Let $u > 0$ be so small that
$[p-2u,p+2u] \subset \sigma U$. For $p-u \le x < z \le p+u$, by
\eqref{eq:secants} we have
\[
 \frac{h(p-u)-h(p-2u)}{u} \le \frac{h(z)-h(x)}{z-x}
                   \le \frac{h(p+2u)-h(p+u)}{u}.
\]
Both bounds tend to $h'(p)$ as $u\downarrow0$. Indeed, we can
write the one on the right as
\[
       2\,\frac{h(p+2u)-h(p)}{2u}-\frac{h(p+u)-h(p)}u ,
\]
and similarly on the left. Since $s < h'(p) < 3s/2$, we can take
$u$ such that all these slopes lie between $s$ and $3s/2$.
Choose a compact interval $I$ with rational endpoints such that
\[
      p \in \operatorname{int}I,\qquad I \subset [p-u,p+u] \subset \sigma U .
\]
By our choice of $p$, $\sigma A \cap \operatorname{int}I$ is
uncountable. This gives us the required $I$ and $s$.

Given $y \in \R$, put
\[
              g(z) = \frac{h(z)-\tau y}{s}
                         \qquad\text{for }z \in I.
\]
Subtracting $\tau y$ leaves the secant slopes unchanged, so
the slopes of $g$ lie in $[1,3/2]$. Also $g$ is convex, since
$s > 0$, and we can take a positive integer $m \ge \|g\|_\infty$
since $g$ is continuous on $I$. Note that $m$ may depend on $y$.

Note that $I$, both signs, $s$ and $m$ were chosen from
countable sets. We can now do the construction simultaneously
for all $f,U$ and $y$.

For $\sigma \in \{-1,1\}$ consider all compact intervals
$I \subset \R$ with rational endpoints such that
$\sigma A \cap \operatorname{int}I$ is uncountable. As $A$ is
analytic so is $\sigma A$, being the continuous image of $A$
under $x \mapsto \sigma x$. Its intersection with the open set
$\operatorname{int}I$ is therefore analytic. By Souslin's
perfect set theorem for analytic sets \cite[Theorem~29.1]{Kechris}
take a Cantor set $S_{\sigma,I} \subset \sigma A \cap \operatorname{int}I$.

Given $I$ as above and $m \in \N$, $m \ge 1$, denote by
$\mathcal G_{I,m}$ the family $\F$ of Lemma~\ref{lem:convex-small}.
Recall that these are the convex functions $g\colon I \to \R$ with
$\|g\|_\infty \le m$ and
\[
        1 \le \frac{g(z)-g(x)}{z-x} \le \frac32
                      \quad\text{for all } x,z \in I,\ x < z .
\]
Here we have compactness in $C(I,\R)$. Indeed, all these functions
are $\frac32$-Lipschitz, since
\[
        |g(z)-g(x)| \le \frac32|z-x| \quad\text{for all }x,z \in I.
\]
Thus a sequence $(g_j)_j$ in the family is equicontinuous and
uniformly bounded by $m$. Passing to a subsequence by
Arzel\`a--Ascoli, let $g_j \to g$ uniformly on $I$. Then
$\|g\|_\infty \le m$. Taking limits, for fixed $x,z \in I$ with
$x < z$ and $t \in [0,1]$, in
\[
  1 \le \frac{g_j(z)-g_j(x)}{z-x} \le \frac32,\qquad
  g_j(tx+(1-t)z) \le t g_j(x)+(1-t)g_j(z)
\]
gives $g \in \mathcal G_{I,m}$. In particular the family of
restrictions to $S_{\sigma,I}$ is compact in $C(S_{\sigma,I},\R)$
by continuity of the restriction map.

For each nonempty relatively open subset $V$ of $S_{\sigma,I}$
we have open sets of arbitrarily small measure intersecting
$g(V)$ for every $g \in \mathcal G_{I,m}$, by Lemma~\ref{lem:convex-small}.
Hence we can apply Lemma~\ref{lem:compact} to this family of
restrictions. We obtain a compact null set $C_{\sigma,I,m}$ such
that $g^{-1}(C_{\sigma,I,m}) \cap S_{\sigma,I}$ contains a Cantor
set for every $g \in \mathcal G_{I,m}$. Put
\[
      B = \bigcup_{\sigma,I,m}\bigcup_{c \in \Q \setminus \{0\}} c C_{\sigma,I,m}.
\]
As the intervals have rational endpoints, $B$ is a countable
union of compact null sets.

We have now constructed $B$ independently of $f$, $U$ and $y$.
For the $I$, $\sigma$ and $m$ found in the first part of the
proof we have $g = (h-\tau y)/s \in \mathcal G_{I,m}$. Thus there
is a Cantor set $T' \subset S_{\sigma,I}$ with $g(T') \subset C_{\sigma,I,m}$.

Since $T' \subset \sigma A \cap I$ and $I \subset \sigma U$,
the set $T = \sigma T'$ is a Cantor subset of $A \cap U$.
On $T$ the function $f$ agrees with $F$, so $f|_T$ is injective.
For every $z \in T'$ we have $h(z) = \tau f(\sigma z)$ and hence
$y-f(\sigma z) = -\tau s g(z)$. Thus
\[
          y-f(T) = -\tau s g(T') \subset -\tau s C_{\sigma,I,m}
                       \subset B,
\]
where the last inclusion holds because $-\tau s$ is a nonzero
rational. We will make the common choice of $B$ in the proof
of Theorem~\ref{thm:main}.
\end{proof}

\recalltheorem{thm:main}{\mainstatement}
\begin{proof}
Let $C_0$ and $B_0$ be the sets constructed in the proofs of
Theorems~\ref{thm:smooth} and~\ref{thm:convex}, respectively.
For all four parts we take the same null $F_\sigma$ set
\[
                        B = B_0 \cup (-C_0).
\]
Since $B_0 \subseteq B$ and $C_0 \subseteq -B$, we may use $B$
in Theorem~\ref{thm:convex} and $C = -B$ in Theorem~\ref{thm:smooth}.

\smallskip
\noindent\emph{\eqref{eq:representations} Real analytic functions.}
Let $f$ be nonconstant and real analytic on an open interval $J$
containing $A$. As observed after Theorem~\ref{thm:smooth}, we
can apply that theorem to $f-y$ for each $y \in \R$. Indeed, $f'$
has only countably many zeros in $J$ and is Lipschitz on every
compact subinterval of $J$. This gives \eqref{eq:representations}
with $-C_0$ in place of $B$.

We can also obtain \eqref{eq:representations} using just $B_0$.
Where can we apply Theorem~\ref{thm:convex}? If $f'' \equiv 0$
then $f$ is affine with nonzero slope, so we can take $U = J$.
Otherwise, neither $f'$ nor $f''$ vanishes identically. Each has
isolated zeros in $J$, whence
\[
                 Z = \{x \in J:f'(x)f''(x) = 0\}
\]
is countable and relatively closed in $J$. Now $A \setminus Z$
is uncountable and the open set $J \setminus Z$ has at most
countably many components. Take a component $U$ for which
$A \cap U$ is uncountable. On $U$ neither derivative changes
sign or vanishes, so $f$ is strictly monotone and either convex
or concave.

In both cases, given $y \in \R$, Theorem~\ref{thm:convex} gives
a Cantor set $T \subset A \cap U$ with $y-f(T) \subset B_0 \subseteq B$.
Also $f|_T$ is continuous and one-to-one. Choosing any $x \in T$
gives $y = f(x)+(y-f(x)) \in f(A)+B$, whence $f(A)+B = \R$.

For example, consider $P(x) = x^3-3x$. Since $P'(x) = 3(x^2-1)$ and $P''(x) = 6x$,
the points $-1,0,1$ divide the line into four open intervals on
each of which $P$ is strictly monotone and either convex or concave.
At least one of these intervals intersects $A$ in an uncountable set.

\smallskip
\noindent\emph{\eqref{eq:sharp} Convex and concave functions.}
Let $f$ be convex or concave on an interval $I$ containing $A$.
If $f(A)$ is countable, then $f(A)+B$ is a countable union of
translates of $B$ and hence is null.

Conversely, suppose $f(A)$ is uncountable. As before we
want to apply Theorem~\ref{thm:convex} on some open interval
of strict monotonicity. Let $J = \operatorname{int} I$ and take
$h = f$ or $h = -f$ so that $h$ is convex on $J$. In particular
$h$ is continuous there.

Suppose first that $h$ is not one-to-one on $J$. Fix $x < z$
in $J$ with $h(x) = h(z)$. Comparing the slopes of secants with
the slope zero of the secant over $[x,z]$ we obtain
\[
   \frac{h(x)-h(w)}{x-w} \le 0\quad\text{if }w \in J,\ w < x,\qquad
   0 \le \frac{h(w)-h(z)}{w-z}\quad\text{if }w \in J,\ w > z .
\]
Hence $h(w) \ge h(x)$ for all $w \in J \setminus [x,z]$. So the
minimum of $h$ on $[x,z]$ is also the minimum on $J$. This
already shows that if $h$ has no minimum on $J$, it is one-to-one
and hence strictly monotone by continuity.

If $h$ attains a minimum on $J$, the set of minimizers is an
interval, possibly a singleton, by convexity. To the left of
this interval $h$ is strictly decreasing. Indeed, given $x < z$
in $J$ to the left of it and any minimizer $p$, by
\eqref{eq:secants} we have
\[
         \frac{h(z)-h(x)}{z-x} \le \frac{h(p)-h(z)}{p-z} < 0.
\]
In the same way $h$ is strictly increasing to the right.

Thus at most two values of $f(A)$ come from the endpoints of
$I$ and at most one from the minimizers. The rest come from
at most two open intervals of strict monotonicity. Since $f(A)$
is uncountable, one of these intervals $U$ has $A \cap U$
uncountable. Now given $y \in \R$ take a Cantor set $T \subset A \cap U$
with $y-f(T) \subset B$ by Theorem~\ref{thm:convex}. As $f$ is
continuous and one-to-one on $U$, we have \eqref{eq:representations}
and hence $f(A)+B = \R$, proving \eqref{eq:sharp}.

\smallskip
\noindent\emph{\eqref{eq:polynomial} and \eqref{eq:scales} Polynomials and dilations.}
Every nonconstant real polynomial is real analytic, so
\eqref{eq:polynomial} follows from \eqref{eq:representations}.
Taking $P(x) = x/\lambda$ for $\lambda \ne 0$ gives \eqref{eq:scales}.
\end{proof}

\begin{remark*}
In Theorem~\ref{thm:convex} we can now replace strict monotonicity
on $U$ by the assumption that $f(A \cap U)$ is uncountable.
More precisely, suppose that $f$ agrees on $A \cap U$ with a
convex or concave function $F$ on $U$. Then the conclusion holds
with the same $B$ if and only if $f(A \cap U)$ is uncountable.

The necessity follows just from injectivity on $T$, since
$f(T)$ is then an uncountable subset of $f(A \cap U)$. Conversely,
suppose that $f(A \cap U)$ is uncountable. As in the proof of
\eqref{eq:sharp}, take $h = F$ or $-F$ so that $h$ is convex.
The minimizers of $h$, if any, give only one value of $F$. The
rest of $U$ consists of at most two open intervals on each of
which $F$ is strictly monotone. At least one such interval $V$
has $A \cap V$ uncountable. Apply Theorem~\ref{thm:convex} on
$V$ to get, for each $y \in \R$, a Cantor set $T \subset A \cap V$
with $y-f(T) \subset B$ and $f|_T$ one-to-one.

For instance, take $U = (-1,1)$ and $F(x) = \max\{0,x\}$. Then
$F$ vanishes on $A \cap (-1,0]$ and $F(x) = x$ on $(0,1)$. So
the conclusion holds if and only if $A \cap (0,1)$ is uncountable.
\end{remark*}
\section{Consequences and examples}\label{sec:examples}

\subsection*{A common interval for a range of dilations}
Let $K \subset \R$ be compact, perfect and nonempty. According to
Jung and Lai \cite[Proposition~4.9]{JL}, to obtain \eqref{eq:scales} it
suffices to find a compact null set $M \subset \R$ such that, for some
$\delta,l > 0$, the sum $K+\lambda M$ contains an interval of length
$l$ for each $1-\delta < \lambda \le 1$. Here even the position of
the interval can be kept fixed.

In fact we can take $[0,1]$ as the common interval and
$[2/3,1]$ as the interval of dilations. For $y \in [0,1]$ and
$\lambda \in [2/3,1]$ we have
\[
 y \in K+\lambda M\quad \Longleftrightarrow \quad
 \frac{x-y}{\lambda} \in -M\text{ for some }x \in K .
\]
Let $I$ be a compact interval containing $K \cup [0,1]$. For
$(\lambda,y) \in [2/3,1] \times [0,1]$ consider the line through
$(y,0)$ with slope $1/\lambda$, i.e., the graph on $\R$ of
\[
                   g_{\lambda,y}(x) = \frac{x-y}{\lambda}.
\]
Restrict these functions to $I$. We have
$g'_{\lambda,y}(x) = 1/\lambda \in [1,3/2]$ for all $x \in I$,
as required in Lemma~\ref{lem:small}. Moreover, they form a
compact family in $C^1(I)$ by continuity in the two parameters.
The restrictions to $K$ therefore form a compact family in
$C(K,\R)$. Taking $S = K$ in Lemmas~\ref{lem:small}
and~\ref{lem:compact} gives a compact null set $C_0 \subset \R$
intersecting $g_{\lambda,y}(K)$ for all these pairs $(\lambda,y)$.
Thus for each pair we have
\[
          c = (x-y)/\lambda,\qquad\text{i.e.,}\quad
          y = x-\lambda c
               \quad\text{for some } x \in K,\ c \in C_0.
\]
Hence $M = -C_0$ satisfies
\[
            [0,1] \subset \bigcap_{2/3 \le \lambda \le 1}(K+\lambda M).
\]

\subsection*{Periodic avoiders}
\begin{corollary}[Closed periodic avoidance]\label{cor:periodic}
Let $A \subset \R$ be a set whose closure contains a nonempty perfect
set. For every $\varepsilon \in (0,1)$ there is a closed, nowhere dense,
$1$-periodic set $E \subset \R$ such that
$$|E \cap I| \ge 1-\varepsilon$$
for every interval $I$ of length one, and $E$ contains no set $f(A)$
with $f$ a nonconstant real analytic function on an open interval
containing $A$. In particular, the same $E$ contains no affine copy of
any nonconstant polynomial image of $A$.
\end{corollary}

\begin{proof}
Let us first see which part of $\overline A$ we can use. If
$A \subset (0,1)$ and $0 \in \overline A$, we cannot use $0$, since
we want to allow, for example, $f(x) = 1/x$. But we can always
use the points in $J = \operatorname{int}(\operatorname{conv} A)$.
Indeed $J$ is contained in every open interval containing $A$.
If $P_0$ is the given perfect set, at most two points of $P_0$ lie
outside $J$. Hence $P_0 \cap J$ is an uncountable Borel set and in
particular is analytic. By Souslin's perfect set theorem for analytic sets
\cite[Theorem~29.1]{Kechris} we can take a Cantor set
$K \subset P_0 \cap J$.

Apply Theorem~\ref{thm:main} to $K$ and let $B$ be the resulting
null set. Taking $y = 0$ in \eqref{eq:representations}, we see that
for every $f$ as in the statement there is an $x \in K$ with
$f(x) \in C:=-B$.
Take $a_j \in A$ with $a_j \to x$. Then $f(a_j) \to f(x)$, so any
open set containing $C$ contains a point of $f(A)$. Note also
that $C$ is dense, since it intersects every affine copy of $K$.

To get periodicity let us project $C$ onto the circle by
$\pi:\R \to \R/\Z$. Identifying the circle with $[0,1)$ we have
\[
           \pi(C) = \bigcup_{j \in \Z}((C-j) \cap [0,1)).
\]
In particular $|\pi(C)| = 0$. Take an open set $O$ in the circle
containing $\pi(C)$ with $|O| < \varepsilon$. Then $\pi^{-1}(O)$
is open, $1$-periodic and contains $C$, so it intersects every
$f(A)$ in the statement and is dense. Hence
$E = \R \setminus \pi^{-1}(O)$ is closed, nowhere dense and contains
none of these images. By periodicity $|E \cap I| = 1-|O|$ for every
interval $I$ of length one. For the last assertion take
$f(z) = u+tP(z)$ with $u \in \R$, $t \ne 0$ and $P$ a nonconstant
real polynomial.
\end{proof}

\subsection*{Sums and products}
Consider the subsums of an absolutely convergent series of
nonzero real numbers $w_j$, $j \ge 1$. Let $D$ be the countable
set of finite subsums and let
\[
      K = \left\{\sum_{j = 1}^\infty\epsilon_j w_j:
                         (\epsilon_j)_{j \ge 1} \in \tree^\N\right\}.
\]
Since $\sum_{j = 1}^\infty |w_j| < \infty$, the series defining $K$
converges uniformly on $\tree^\N$. Thus $K$ is compact, being the
continuous image of $\tree^\N$, and $D$ is dense in $K$ since
every partial sum belongs to $D$.

A point $x \in K$ may have many expansions. Take any one of
them, say $x = \sum_{j = 1}^\infty \epsilon_j w_j$. Replacing
$\epsilon_j$ by $1-\epsilon_j$ and leaving all the other digits
unchanged gives
\[
     x_j = x+(1-2\epsilon_j)w_j \in K,\qquad
     0 < |x_j-x| = |w_j| \to 0\quad\text{as }j \to \infty.
\]
So $K$ has no isolated points. For $K$ we have all the conclusions
of Theorem~\ref{thm:main}, and for $D$ those of
Corollary~\ref{cor:periodic}. Note that for $D$ we cannot take
$\varepsilon = 0$ in that corollary. Indeed, by periodicity $E$
would have full measure in $\R$ and so would the countable
intersection $\bigcap_{d \in D}(E-d)$, each of whose elements
$t$ gives $t+D \subset E$.

For example, if $w_j = 2^{-j}$ we have $K = [0,1]$. We can also
obtain every symmetric Cantor set constructed as follows. Starting
with $[0,1]$, at step $j \ge 1$ keep the two end intervals of length
$l_j$ in each interval of length $l_{j-1}$, where $l_0 = 1$ and
$0 < 2l_j < l_{j-1}$. At this step the left endpoint either stays
fixed or moves to the right by $w_j = l_{j-1}-l_j$. So the left
endpoints at step $n$ are precisely the points
\[
             \sum_{j = 1}^n\epsilon_j w_j,\qquad
                          \epsilon_1,\ldots,\epsilon_n \in \{0,1\}.
\]
The set of left endpoints over all $n$ is $D$. Since $l_j \to 0$
as $j \to \infty$, the Cantor set is $K$.

As observed by Kolountzakis \cite[Section~1.2]{Kol}, the existence
of a set of positive measure containing no affine copy of $D$ also
follows from Bourgain's theorem on sums of three infinite sets
\cite{Bou}. Indeed, splitting the indices into three infinite
classes gives $D = D_1+D_2+D_3$, where each $D_i$ consists of the
finite subsums over the corresponding class. Each $D_i$ is infinite
since it contains a sequence of nonzero terms tending to zero.

For the Cantor set $K$ itself, let $B$ be the null set given by
Theorem~\ref{thm:main}. Then $[0,1] \setminus (-B)$ has measure one
and contains no affine copy of $K$. This recovers the conclusion of
Kolountzakis \cite[Theorem~1.3]{Kol} without any restriction on
how fast the lengths $l_j$ tend to zero.

Suppose now that $A_1,\ldots,A_k$ are nonempty subsets of $\R$
and $A_1$ is perfect. To find a nonempty perfect subset of
$A_1+\cdots+A_k$ it suffices to fix $a_i \in A_i$ for $2 \le i \le k$.
Indeed, the sum contains the translate $A_1+a_2+\cdots+a_k$.

We can do the same for many functions of several variables.
Let $A_1,\ldots,A_k$ be nonempty compact spaces, with $A_1$
without isolated points, and let
$g:A_1 \times \cdots \times A_k \to \R$ be continuous. All we need
is one choice of $a_i \in A_i$ for $2 \le i \le k$ for which
\[
                  x\longmapsto g(x,a_2,\ldots,a_k)
\]
is one-to-one on $A_1$. Indeed, by compactness this map is a
homeomorphism onto its image. So we have found a nonempty
perfect subset of $g(A_1 \times \cdots \times A_k)$. Applying
Theorem~\ref{thm:main} to this subset we get, for instance,
a set $E \subset \R$ of full measure containing none of the sets
$P(g(A_1 \times \cdots \times A_k))$ for $P$ a nonconstant real
polynomial. Here $E$ may depend on $g$ and $A_1,\ldots,A_k$.

\subsection*{Supports of pseudofunctions}
We will use the same observation about perfect subsets for a
class of sets arising in harmonic analysis. Let us recall briefly
the notation. For a distribution $S$ on $\R$, i.e., a continuous
linear functional on $C_c^\infty(\R)$, we have
\[
 \langle S,\psi_j\rangle \to \langle S,\psi\rangle
 \quad\text{if}\quad
 \|\psi_j^{(l)}-\psi^{(l)}\|_\infty \to 0\quad\text{for all integers }l \ge 0
\]
when all the test functions are supported on a fixed compact set.
The complement of $\operatorname{supp} S$ is the largest open set
$U$ on which $S$ vanishes, i.e., $\langle S,\psi\rangle = 0$ for
all $\psi \in C_c^\infty(U)$. For $\varphi$ smooth we put
$\langle\varphi S,\psi\rangle = \langle S,\varphi\psi\rangle$.

If $K = \operatorname{supp} S$ is compact, we can apply $S$ to any
smooth function $\psi$ by first multiplying $\psi$ by a fixed
$\chi \in C_c^\infty(\R)$ equal to $1$ near $K$. Indeed the
difference for two choices of $\chi$ vanishes near $K$. In
particular, writing $e_u(x) = e^{2\pi iux}$, we have
\[
   \widehat S(\xi) = \langle S,e_{-\xi}\rangle
                  = \langle S,\chi e_{-\xi}\rangle .
\]
As $\xi_j \to \xi$ the functions $\chi e_{-\xi_j}$ converge to
$\chi e_{-\xi}$ uniformly with all derivatives. Thus $\widehat S$
is continuous. We call $S$ a \emph{pseudofunction} if
$\widehat S(\xi) \to 0$ as $|\xi| \to \infty$. In this case
$\widehat S$ is bounded. A finite Borel measure $\mu$ on $\R$ is
called a \emph{Rajchman measure} if $\widehat\mu(\xi) \to 0$ as
$|\xi| \to \infty$. In particular, every compactly supported
Rajchman measure is a pseudofunction.

Let $\mu$ be a Rajchman probability measure with support contained
in $A \subset \R$. We do not need the support to be bounded. Indeed,
by \cite[Proposition~4.1]{IKMRY} $\mu$ has no atoms. An isolated
point of $\operatorname{supp}\mu$ would have positive mass, so
$\operatorname{supp}\mu$ is a nonempty perfect set. Applying
Corollary~\ref{cor:periodic} to $A$, just for nonconstant affine
maps, we recover the periodic avoidance theorem proved jointly
with A.~Iosevich, N.~Kulkarni, N.~Mora Cu\'ellar and I.~Rojas Aravena
\cite[Theorem~1.5]{IKMRY}. Taking $E \cap [0,1]$ we also recover
the compact set in \cite[Corollary~1.6]{IKMRY}.

If we work on $\R/\Z$ we simply take $\widehat S(n) =
\langle S,e_{-n}\rangle$ for $n \in \Z$. A compact subset of the
circle is a \emph{set of multiplicity}, or an $M$-set, if and only
if it supports a nonzero distribution whose Fourier coefficients
tend to zero as $|n| \to \infty$. For this characterization see
\cite[Theorem~13]{Korner}, and for the general theory see
\cite{KechrisLouveau}.

\begin{corollary}[Pseudofunction supports and multiplicity sets]
\label{cor:pseudofunction}
Suppose that $A \subset \R$ contains the support of a nonzero compactly
supported pseudofunction, or is the lift of a compact $M$-set to a
fundamental interval $[a,a+1)$. Then there is a null $F_\sigma$
set $B\subset\R$ such that for every $y\in\R$ and every nonconstant
real analytic function $f$ on an open interval containing $A$,
there is a Cantor set $T\subset A$ satisfying \eqref{eq:representations}.
If $\overline A$ contains such a support or the lift of such an
$M$-set, the periodic conclusion of Corollary~\ref{cor:periodic}
still holds.
\end{corollary}

\begin{proof}
Let $S$ be a nonzero pseudofunction of compact support $K$
in $\R$. As for Rajchman measures, it suffices to see that $K$
has no isolated points. Suppose $p$ is one. We will localize $S$
at $p$ and look at its Fourier transform in two ways.

Take $r > 0$ with $K \cap (p-r,p+r) = \{p\}$ and a function
$\varphi \in C_c^\infty((p-r,p+r))$ equal to one near $p$.
Then $\varphi S$ is supported on $\{p\}$ and is nonzero, since
it agrees with $S$ near $p$. By the structure theorem for
distributions supported at one point \cite[Theorem~2.3.4]{Hormander},
\[
     \varphi S = \sum_{j = 0}^l c_j\delta_p^{(j)},\qquad
     \widehat{\varphi S}(\xi) = e_{-\xi}(p)
                            \sum_{j = 0}^l c_j(2\pi i\xi)^j .
\]
Here $\delta_p$ denotes the point mass at $p$, so that
$\langle\delta_p^{(j)},\psi\rangle = (-1)^j\psi^{(j)}(p)$.

Here is a proof of the first equality. For test functions
supported in a fixed compact neighbourhood of $p$ we have
\[
       |\langle\varphi S,\psi\rangle|
         \le M\max_{0 \le j \le l}\|\psi^{(j)}\|_\infty
\]
for some $M$ and some integer $l \ge 0$. Indeed, if this failed
we could take, for each $l$, a test function $\psi_l$ for which
the left hand side is one and
$\max_{0 \le j \le l}\|\psi_l^{(j)}\|_\infty < 1/(l+1)$. This would
contradict continuity, since for each fixed $j$ the derivatives
$\psi_l^{(j)}$ would tend uniformly to zero as $l \to \infty$.

Fix such $M,l$. Suppose that $\psi \in C_c^\infty(\R)$ satisfies
$\psi^{(i)}(p) = 0$ for every $0 \le i \le l$. Take
$\eta \in C_c^\infty((-1,1))$ equal to one near zero and write
$\eta_s(x) = \eta((x-p)/s)$ for $s > 0$. We have
\[
     \langle\varphi S,\psi\rangle = \langle\varphi S,\eta_s\psi\rangle,
\]
since the two test functions agree near $p$. For $s$ small we
can apply the above bound to $\eta_s\psi$. By Taylor's theorem,
$\psi^{(i)}(x) = O(s^{l+1-i})$ for $|x-p| \le s$ and $0 \le i \le l$.
Hence, for $0 \le j \le l$,
\[
 \|(\eta_s\psi)^{(j)}\|_\infty
 \le \sum_{i = 0}^j \binom ji s^{-(j-i)}
       \|\eta^{(j-i)}\|_\infty
       \sup_{|x-p| \le s}|\psi^{(i)}(x)|
 = O(s^{l+1-j}).
\]
Letting $s\downarrow0$ gives $\langle\varphi S,\psi\rangle = 0$.
So the pairing is a linear combination of the values of $\psi$
and its first $l$ derivatives at $p$, as claimed.

It follows that $|\widehat{\varphi S}|$ is the absolute value of
a nonzero polynomial. Let us see why $\widehat{\varphi S}$ must
also tend to zero at infinity. With the cutoff $\chi$ chosen
above we have by Fourier inversion
\[
   \chi\varphi e_{-\xi}
         = \int_\R\widehat\varphi(u)\chi e_{u-\xi}\,du .
\]
For fixed $\xi$ the $j$th derivative in $x$ of $\chi e_{u-\xi}$
is $O((1+|u|)^j)$. As $\widehat\varphi$ decreases faster than
any power, the integral converges uniformly with all derivatives
and the functions have support in $\operatorname{supp}\chi$.
Applying $S$ under the integral we obtain
\[
 \widehat{\varphi S}(\xi)
   = (\widehat\varphi*\widehat S)(\xi)
   = \int_\R\widehat\varphi(u)\widehat S(\xi-u)\,du
       \longrightarrow 0\qquad\text{as }|\xi| \to \infty
\]
by dominated convergence, with majorant
$\|\widehat S\|_\infty|\widehat\varphi|$. This contradiction
shows that $K$ is perfect.

On $\R/\Z$ take a nonzero distribution $S$ supported on the
given compact $M$-set and such that $\widehat S(n) \to 0$ as
$|n| \to \infty$. If $p$ were isolated in $K = \operatorname{supp}S$,
we could take $\varphi$ as before in a coordinate arc about $p$.
The same structure theorem in this arc gives, for some nonzero
polynomial $Q$,
\[
  e_{-n}(p)Q(n) = \langle S,\varphi e_{-n}\rangle
           = \sum_{k \in \Z}\widehat\varphi(k)\widehat S(n-k).
\]
For the last equality we used that the Fourier series of $\varphi$
converges uniformly with all derivatives. Here
$\sum_{k \in \Z}|\widehat\varphi(k)| < \infty$ and $(\widehat S(n))_n$
is bounded, so again the right hand side tends to zero as
$|n| \to \infty$, a contradiction.

Thus $K$ is perfect also on the circle. Its lift to $[a,a+1)$
need not be closed. But $K \setminus \{a\bmod1\}$ is an uncountable
Borel set and hence contains a Cantor set by Souslin's perfect
set theorem for analytic sets \cite[Theorem~29.1]{Kechris}.
The lift of this Cantor set is compact in $(a,a+1)$, since the
projection maps $(a,a+1)$ homeomorphically onto the circle with
$a\bmod1$ removed.

In either case we can now apply Theorem~\ref{thm:main} to the
nonempty perfect subset of $A$ we have found. If we only have
the hypothesis for $\overline A$, we apply Corollary~\ref{cor:periodic}.
\end{proof}

\subsection*{An example with few points at every small scale}
How few intervals of radius $r$ can suffice to cover a Cantor set?
For a bounded set $V \subset \R$ and $r > 0$, let $N(V,r)$ be the
least number of closed intervals of radius $r$ needed to cover $V$.
In \cite[Theorem~2.3]{MY} we proved that $V$ is not measure
universal if
\[
              \limsup_{r\downarrow0}\frac{N(V,r)}{\log(1/r)} = \infty.
\]
As promised in the introduction, we give an example of a Cantor
set $K \subset \R$ for which this quotient tends to zero. We can also arrange that
\[
       x+y = z+w,\quad x,y,z,w \in K
           \quad \Longrightarrow \quad \{x,y\} = \{z,w\}.
\]
Nevertheless we have all the conclusions of Theorem~\ref{thm:main}.

We will split only one interval at each step. Starting with
a nondegenerate closed bounded interval, we will therefore have
$j+1$ intervals at step $j$. Suppose we manage to take all of
them of length at most $e^{-j^2}$. Then for
$e^{-(j+1)^2} \le r < e^{-j^2}$ we can cover the limit set $K$
with the $j+2$ intervals of step $j+1$, so
\[
        \frac{N(K,r)}{\log(1/r)} \le \frac{j+2}{j^2} \to 0
                                     \qquad\text{as }j \to \infty .
\]

How do we make sure that every interval eventually splits?
Keep the intervals in a list. If the list at step $j-1$ is
$I_1,\ldots,I_j$, at step $j$ replace it by
\[
              I'_2,\ldots,I'_j,\ I'_{1,0},\ I'_{1,1}.
\]
Here $I'_i \subset \operatorname{int} I_i$ for $2 \le i \le j$,
and $I'_{1,0},I'_{1,1}$ are disjoint subintervals of
$\operatorname{int} I_1$, in this order from left to right.
We always take nondegenerate closed intervals. Thus we split
the first interval, shrink all the others and put the two new
ones last. For example if $j \ge 2$ the next interval to split is
$I'_2$. Each interval moves one place forward at every step until
it comes first and is split.

We can also arrange that the sums of two of the intervals at
step $j$ are disjoint for distinct unordered pairs, allowing
repetitions. Indeed the possible centres $c_1,\ldots,c_{j+1}$
of the new intervals form a nonempty open subset of $\R^{j+1}$.
For $i \le k$, $l \le m$ and $(i,k) \ne (l,m)$ the equation
\[
                         c_i+c_k = c_l+c_m
\]
defines a proper hyperplane, even if $i = k$ or $l = m$. Choose
the centres outside this finite union of hyperplanes and let
$d > 0$ be the minimum distance between distinct sums of centres.
Taking the radii sufficiently small, in particular less than
$\min\{d/4,e^{-j^2}/2\}$, we have the required inclusions and
lengths, and the sums are disjoint since each has radius less
than $d/2$.

Take for $K$ the intersection of the successive unions of intervals.
As each branch splits infinitely often and the diameters tend to
zero, the choices at the splits give a continuous bijection from
$\tree^\N$ onto $K$, and hence a homeomorphism. Finally, given
$x,y,z,w \in K$ with $x+y = z+w$, take a step at which distinct
elements of $\{x,y,z,w\}$ lie in different intervals. By disjointness
of the sums, $x,y$ and $z,w$ lie in the same unordered pair of
intervals. Thus $\{x,y\} = \{z,w\}$.

\subsection*{Why the convex conclusion imposes an extra condition}
Given an uncountable analytic set $A \subset \R$, we can choose
the null set $C$ in Theorem~\ref{thm:smooth} so that $B = -C$ also
works in Theorem~\ref{thm:convex}. Does \emph{every} choice of $C$
in Theorem~\ref{thm:smooth} have this property?

If so, applying Theorem~\ref{thm:convex} with $y = 0$ to a strictly
increasing convex function $F\colon \R \to \R$ would give a Cantor
set $T \subset A$ with $-F(T) \subset -C$, that is, $F(T) \subset C$.
The following example shows that $C$ can even be disjoint from $F(A)$.

\begin{proposition}\label{prop:separation}
There exist a Cantor set $K\subset\R$ of packing dimension zero
and a null $F_\sigma$ set $C\subset\R$ with the following property.
For every open interval $J\supset K$, every $0<\alpha\le1$ and
every $g\in C^{1,\alpha}_{\mathrm{loc}}(J)$ such that $g'(p)\ne0$
for some $p\in K$, there is a Cantor set $T\subset K$ such that
\[
                   g(T)\subset C
             \qquad\text{and}\qquad g|_T\text{ is one-to-one}.
\]
Yet there is a strictly increasing convex function $F\colon\R\to\R$
of class $C^1$ such that $C\cap F(K)=\varnothing$.
\end{proposition}

The condition on $g'$ is equivalent to the one in
Theorem~\ref{thm:smooth} for $A = K$. Indeed, if $g'(p) \ne 0$ at
one point of $K$, then $g'$ is nonzero on a neighbourhood of $p$.
Every such neighbourhood intersects $K$ in an uncountable set
since $K$ is perfect.

\begin{proof}
We want to choose a convex $F$ of class $C^1$ whose derivative
behaves very differently on $K$ from that of any of the functions
$g$ in the statement. More precisely, we want $h = F'|_K$ to be
continuous and increasing, but to fail to be H\"older of any
positive order on \emph{every} infinite subset of $K$.

For this we will use the same digits to describe $x$ and $h(x)$.
If the expansions of $x,z \in K$ first differ in the $j$th
digit we will have
\[
        |x-z|\ \text{of order }2^{-j^2},\qquad
        |h(x)-h(z)|\ \text{of order }3^{-j}.
\]
The second quantity tends to zero more slowly than any positive
power of the first.

Let $r_j = 2^{-j^2}$ for $j \ge 1$ and put
\[
 K = \left\{\sum_{j = 1}^\infty\omega_j r_j:(\omega_j)_j \in \tree^\N\right\},
 \qquad h\left(\sum_{j = 1}^\infty\omega_j r_j\right)
                = 1+\sum_{j = 1}^\infty\omega_j3^{-j}.
\]
To see that this defines $h$, note that
\[
 \frac{r_{j+1}}{r_j} = 2^{-2j-1} \le \frac18,\qquad
 \sum_{i > j}r_i \le \frac87 r_{j+1} < r_j,\qquad
 \sum_{i > j}3^{-i} = \frac{3^{-j}}2 .
\]
Both series converge uniformly, and the first differing digit
determines the order for both sums. Thus the first coding map
is a continuous bijection from $\tree^\N$ onto $K$ and hence
a homeomorphism. It follows that $h$ is well defined, continuous
and strictly increasing on $K$. Changing only the $j$th digit
changes $x$ by $2^{-j^2}$ in absolute value and $h(x)$ by $3^{-j}$.
For instance, for $j = 3$ these distances are $1/512$ and $1/27$,
respectively.

Fixing the first $j$ digits of a point of $K$ and letting the
others vary gives what we call a cylinder of length $j$. There
are $2^j$ such cylinders, each of diameter at most
$\sum_{i > j}r_i \le 2r_{j+1}$. Thus one interval of radius $r$
per cylinder suffices if $2r_{j+1} \le r < 2r_j$. For $j \ge 2$
we have
\[
 \frac{\log N(K,r)}{\log(1/r)} \le
 \frac{\log(2^j)}{\log(1/(2r_j))}
       = \frac{j}{j^2-1} \longrightarrow 0
                           \qquad\text{as }j \to \infty.
\]
In particular the upper box dimension of $K$ is zero, and so is
the packing dimension, which is bounded above by it.

We extend $h$ to $\R$ by affine interpolation in each bounded
complementary interval of $K$, taking $h(x) = h(\min K) = 1$ for
$x < \min K$ and $h(x) = h(\max K) = 3/2$ for $x > \max K$. This gives
a nondecreasing continuous function. Indeed, we already have
continuity on $K$ and on the closure of each complementary
interval. If $x_n \to x \in K$ with $x_n$ in distinct bounded gaps
$(a_n,b_n)$, then $b_n-a_n \to 0$ by disjointness and boundedness
of their union. Hence $a_n,b_n \to x$ and
\[
               h(a_n) \le h(x_n) \le h(b_n),
\]
so $h(x_n) \to h(x)$ as well.

Let $F(x) = \int_0^x h(u)\,du$. Since $h$ is continuous and
nondecreasing, $F$ is convex and of class $C^1$. By the bounds
$1 \le h \le 3/2$, for $x < z$ we have
\[
      z-x \le F(z)-F(x) \le \tfrac32(z-x).
\]
In particular $F$ is a strictly increasing bi-Lipschitz bijection
of $\R$ onto itself, since $F(x)$ tends to $\pm\infty$ as
$x \to \pm\infty$.

Now let $x,z \in K$ first differ at position $j$. The digits after
the $j$th may differ as well. Since $r_{i+1}/r_i = 2^{-2i-1} \le 1/8$, we have
$\sum_{i > j}r_i \le 2r_{j+1}$ and
$\sum_{i > j}3^{-i} = 3^{-j}/2$, so
\begin{equation}\label{eq:gaps}
       \bigl||x-z|-r_j\bigr| \le 2r_{j+1},
       \qquad |h(x)-h(z)| \ge 3^{-j}/2.
\end{equation}
For example, if $j = 3$, the later digits can reduce the distance
between $h(x)$ and $h(z)$ from $1/27$ to $1/54$, but no further.
For any $\alpha > 0$ we obtain
\[
     \frac{|h(x)-h(z)|}{|x-z|^\alpha}
          \ge \frac{3^{-j}}{2(2r_j)^\alpha}
          = \frac{2^{\alpha j^2}}{2^{1+\alpha}3^j}
                       \longrightarrow\infty
\]
as $j \to \infty$. In any infinite subset
of $K$ we can find two distinct points in the same cylinder of
arbitrarily large generation. Thus $h$ fails to be $\alpha$-H\"older
on each such subset.

Since $F' = h$, Theorem~\ref{thm:smooth} does not apply to $F$.
But can we remove $F(K)$ from the null sets given by that theorem
and still obtain the required Cantor set for every $g$ in the
proposition? The key point is that near any point of $K$ where
$g'$ does not vanish, only countably many points of $K$ can be
mapped by $g$ into $F(K)$.

Let $0 < \alpha \le 1$, let $I$ be a nondegenerate compact interval, and
let $g \in C^{1,\alpha}(I)$ with $\inf_I|g'| > 0$. We claim that the set
$$X = K \cap \operatorname{int}I \cap g^{-1}(F(K))$$
is countable. Since $g'$ is continuous and bounded away from
zero on $I$, it has constant sign there. By the mean value theorem
$g$ is bi-Lipschitz on $I$. The same is true of
$\phi = F^{-1}\circ g$, which is $C^1$ since $F' \ge 1$.

Take distinct $x,z \in X$. We can use \eqref{eq:gaps} both for
$x,z$ and for $\phi(x),\phi(z)$, since all four points belong
to $K$. Write $j$ and $k$ for the positions of the first differing
digits of the first and the second pair, respectively. We get
\[
 \left|\frac{|x-z|}{r_j}-1\right| \le 2\frac{r_{j+1}}{r_j},
 \qquad
 \left|\frac{|\phi(x)-\phi(z)|}{r_k}-1\right| \le 2\frac{r_{k+1}}{r_k}.
\]
As $|x-z| \to 0$ we also have $|\phi(x)-\phi(z)| \to 0$ since
$\phi$ is Lipschitz. The inverse of the coding map is uniformly
continuous on the compact set $K$, so both $j$ and $k$ tend to
infinity. Since
$r_{j+1}/r_j \to 0$, this gives
\[
                \frac{|\phi(x)-\phi(z)|}{|x-z|}
                           = (1+o(1))\frac{r_k}{r_j}.
\]
Suppose $k \ne j$. For $k > j$ we have $r_k/r_j \le 2^{-2j-1}$,
whereas for $k < j$ we have $r_k/r_j \ge 2^{2j-1}$. Neither is
possible for $j$ large, since the quotient on the left is bounded
above and away from zero by the bi-Lipschitz property of $\phi$.
Hence $k = j$ for $|x-z|$ sufficiently small. In particular, if
$x \in X$ is not isolated in $X$, letting $z \to x$ through other
points of $X$ gives $|\phi'(x)| = 1$. Differentiating
$g = F\circ\phi$ at such a point we get
\[
                 |g'(x)| = h(\phi(x))\,|\phi'(x)| = h(\phi(x)).
\]
If $X$ were uncountable we would have infinitely many such $x$,
since a subset of $\R$ has only countably many isolated points.
On the infinite set of their images under $\phi$ we would have
$h = |g'|\circ\phi^{-1}$. This is impossible, since $g'$ is
$\alpha$-H\"older and $\phi^{-1}$ is Lipschitz, whereas $h$ is
not $\alpha$-H\"older on any infinite subset of $K$.

We can now construct $C$. Each cylinder $S$ of $K$ is itself a
Cantor set, since after fixing the initial digits we are free to
choose all the remaining ones. Apply Theorem~\ref{thm:smooth} to
each $S$, denote the resulting null $F_\sigma$ set by $C_S$, and put
\[
                 C = \left(\bigcup_S C_S\right) \setminus F(K).
\]
This is a null $F_\sigma$ set, since there are only countably
many cylinders and $\R \setminus F(K)$ is open.

Why did we use all the cylinders? Given $J,\alpha$ and $g$ as
in the proposition, take $p \in K$ with $g'(p) \ne 0$. Choose a
compact interval $I \subset J$ with $p \in \operatorname{int}I$ and
$\inf_I|g'| > 0$. Since the diameters of the cylinders containing
$p$ tend to zero, we can choose one of them, $S$, contained in
$\operatorname{int}I$. Thus $g'$ is nonzero on all of $S$.

By the choice of $C_S$, there is a Cantor set $T_0 \subset S$
such that $g(T_0) \subset C_S$ and $g|_{T_0}$ is one-to-one.
Our claim applied to $g$ on $I$ shows that
$T_0 \cap g^{-1}(F(K))$ is countable. Hence
$T_0 \setminus g^{-1}(F(K))$ is an uncountable Borel set.
By Souslin's perfect set theorem for analytic sets
\cite[Theorem~29.1]{Kechris}, it contains a Cantor set $T$.
Then $g|_T$ is one-to-one and $g(T) \subset C_S \setminus F(K) \subset C$.
\end{proof}

\section{An extension to higher dimensions}\label{sec:higher}

Let $d$ be a positive integer. What changes if we try to repeat
the proof of Theorem~\ref{thm:smooth} in $\R^d$? On the line we
chose the points in each pair so that $a < b$. Thus every chord
had the same direction. In dimension $d \ge 2$, even in an
arbitrarily small ball in $\R^d$ we can find two perpendicular
chords. Shrinking the ball alone therefore gives us no control
over the directions.

We will choose a unit vector $e$ and pairs $a,b$ whose directions
are all close to $e$. To see why this helps, note that for any
linear map $L\colon \R^d \to \R^d$ and any distinct $a,b \in \R^d$,
\[
  \left|\frac{L(b-a)}{|b-a|}-Le\right|
  \le \|L\|\left|\frac{b-a}{|b-a|}-e\right|.
\]
In the proof $L$ will be the derivative of a map $g$ at a point
$p$ where $Dg(p)$ is invertible. We can then choose a nonzero
coordinate of $Dg(p)e$ and use that same coordinate for every
pair in the tree. The choice of coordinate may depend on $g$.

In this section we use compact cubes in the definition of the
local H\"older condition. By $C^1$ on a closed cube we mean that
the function and its first derivatives extend continuously to the
cube from its interior.

\begin{corollary}\label{cor:hd}
Let $A \subset \R^d$ be uncountable and analytic. There is a null
$F_\sigma$ set $B \subset \R^d$ with the following property. Let
$f\colon U \to \R^d$ belong to $C^{1,\alpha}_{\mathrm{loc}}(U)$ for
some $0<\alpha\le1$ and some open set $U\subseteq\R^d$ containing
$A$, and suppose that
$$\{x \in A:Df(x)\text{ is invertible}\}\text{ is uncountable}.$$
Then, for every $y \in \R^d$, there is a Cantor set $T \subset A$ such
that $f|_T$ is injective and $y-f(T) \subset B$.
Consequently $f(A)+B = \R^d$, and the dense conull $G_\delta$ set
$\R^d\setminus(-B)$ contains no such image $f(A)$.
If $A = K$ is perfect, it is enough that $Df$ be invertible at one
point of $K$.
\end{corollary}

In particular, an analytic subset of $\R^d$ is full measure
universal for invertible affine maps if and only if it is
countable, as in Corollary~\ref{cor:analytic}. Indeed, for
$f(x) = Lx+u$ with $L$ invertible, $Df(x) = L$ at every point.
For a countable set $A$ and a set $G$ of full measure, any
$u \in \bigcap_{a \in A}(G-a)$ gives $u+A \subset G$, and this
intersection still has full measure in $\R^d$.

\begin{proof}
As in the one-dimensional case we first consider a compact
family $\F \subset C^1(Q,\R^d)$, where $Q \subset \R^d$ is a
closed cube. Write $g = (g_1,\ldots,g_d)$ for $g \in \F$.
Suppose that for some $0 < \mu \le M$ we have, for every $g \in \F$,
\[
 \|g\|_\infty \le M,\qquad
 \mu \le |Dg(x)e| \le M
          \quad\text{for all }x \in Q\text{ and all unit vectors }e.
\]
Take a nonempty compact perfect set $S \subseteq Q$. As before
we will apply Lemma~\ref{lem:compact}, now with $m = d$. Since
restriction is continuous, the restrictions of the $g$'s to $S$
form a compact family in $C(S,\R^d)$. Let $V$ be a nonempty
relatively open subset of $S$ and $\varepsilon > 0$. We have to
find an open set $G \subset \R^d$ of measure less than $\varepsilon$
intersecting every $g(V)$.

Suppose we have chosen $p \in V$ and a unit vector $e$. For a
given $g \in \F$, we would like to work with just one of the
$g_k$'s. Which one? Since $|Dg(p)e| \ge \mu$, we have
\[
         \max_{1 \le k \le d}|(Dg(p)e)_k| \ge \mu/\sqrt d .
\]
Moreover, in order to bring this coordinate into $[1,3/2]$ we have
only finitely many changes of scale to consider. Indeed, the open
sets $\{a \in \R:1 < a/c < 3/2\}$, as $c$ ranges over
$\R \setminus \{0\}$, cover the compact set
$\{a \in \R:\mu/\sqrt d \le |a| \le M\}$. Take a finite subcover
indexed by $c \in \Lambda$ and put
\[
         \beta = \min_{c \in \Lambda}|c|,\qquad D = [-M/\beta,M/\beta].
\]
Note that this choice is independent of $p,e$ and $g$.

Fix $n \ge 8$ and take $0 < \eta < 1/3$ such that
$(1+2M)\eta \le \beta/n$. By equicontinuity of the derivatives we
can take an open ball $O \subset \R^d$ intersecting $V$ such that
\[
       \|Dg(x)-Dg(z)\| \le \eta
          \qquad\text{for all }x,z \in O \cap Q\text{ and all }g \in \F,
\]
where we use the operator norm. We claim that there is a unit
vector $e$ and a nonempty relatively open set $W \subset V \cap O$
such that in \emph{every} nonempty relatively open subset of $W$
we can find distinct points $a,b$ with
\begin{equation}\label{eq:direction}
           \left|\frac{b-a}{|b-a|}-e\right| < \eta .
\end{equation}
Indeed, let $B(e_1,\eta),\ldots,B(e_l,\eta)$ be a finite
cover of the unit sphere with $|e_i| = 1$ for $1 \le i \le l$.
Start with $W_0 = V \cap O$. If $e_1$ does not work in $W_0$,
there is a nonempty relatively open set $W_1 \subseteq W_0$
such that
\[
 \frac{b-a}{|b-a|} \notin B(e_1,\eta)
                     \qquad\text{for all distinct }a,b \in W_1.
\]
Try $e_2$ in $W_1$. If this fails, we obtain a nonempty
relatively open $W_2 \subseteq W_1$ in which we can exclude
both balls, and so on. If we obtained $W_l$, it would be a
nonempty relatively open subset of $S$ with no two distinct
points, since their direction would have to lie in one of the
balls. This contradicts perfectness of $S$.

Taking $W_\varnothing = W$ we construct a tree as in
Lemma~\ref{lem:small}. Given $W_v$ nonempty and relatively open
in $W$, choose $a_v,b_v \in W_v$ as in \eqref{eq:direction} and put
\[
 d_v = |b_v-a_v|,\qquad e_v = \frac{b_v-a_v}{d_v},\qquad
 W_{vi} = W_v \cap B(a_v+i d_v e_v,\eta d_v)
                     \quad\text{for }i = 0,1 .
\]
Thus the balls are centred at $a_v$ and $b_v$ respectively.
Both $W_{v0}$ and $W_{v1}$ are nonempty and relatively open
in $W$, so we can use \eqref{eq:direction} again in each of
them with the same $e$. Continue up to level $n$ and fix a
point $x_\sigma \in W_\sigma$ for each $\sigma \in \tree^n$.

Apply Lemma~\ref{lem:finite} on the line with $D$ and the numbers
$d_v$. This gives a compact set $H \subset D$ satisfying
\eqref{eq:Hsize}. Take $p \in W$. Given $g \in \F$, choose
$k \in \{1,\ldots,d\}$ and then $c \in \Lambda$ so that
\[
  \mu/\sqrt d \le |(Dg(p)e)_k| \le M,\qquad
            t = \frac{(Dg(p)e)_k}{c} \in [1,3/2].
\]
We claim that we can use Lemma~\ref{lem:finite} with
\[
          y_\sigma = \frac{g_k(x_\sigma)}c,\qquad
          u_v = \frac{g_k(a_v)}c,\qquad t_v = t .
\]
Indeed $|y_\sigma| \le M/\beta$ since $|c| \ge \beta$, so
$y_\sigma \in D$. It remains to prove \eqref{eq:geometry}.

To compare the secant with $Dg(p)e$ we have to allow for two
errors, one in the derivative and one in the direction. Since
the segment from $a_v$ to $b_v$ is contained in $O \cap Q$,
\[
       \frac{g(b_v)-g(a_v)}{d_v}
                  = \int_0^1 Dg(a_v+s d_v e_v)e_v\,ds .
\]
For a segment on the boundary of $Q$ this follows by taking
limits from the interior. Thus, using $|e_v| = 1$, we get
\begin{align*}
 \left|\frac{g(b_v)-g(a_v)}{d_v}-Dg(p)e\right|
  &\le \int_0^1\|Dg(a_v+s d_v e_v)-Dg(p)\|\,ds
                          +\|Dg(p)\|\,|e_v-e|\\
  &\le \eta+M\eta .
\end{align*}
Finally, whenever $vi \preceq \sigma$ we have
$|x_\sigma-(a_v+i d_v e_v)| \le \eta d_v$. Since $g$ is
$M$-Lipschitz, for such $\sigma$ we obtain
\begin{align*}
 \left|\frac{g(x_\sigma)-g(a_v)}{d_v}-iDg(p)e\right|
 &\le \frac{|g(x_\sigma)-g(a_v+i d_v e_v)|}{d_v}+i(\eta+M\eta)\\
 &\le M\eta+i(\eta+M\eta) \le \frac{\beta}{n}.
\end{align*}
Taking the $k$th coordinate and dividing by $c$ gives
\[
   \left|\frac{y_\sigma-u_v}{d_v}-it\right|
           \le \frac{\beta}{n|c|} \le \frac1n .
\]
This proves the claim, so $y_\sigma \in H$ for some leaf $\sigma$,
i.e., $g_k(x_\sigma) \in cH$.

What can we say about $g(x_\sigma)$ itself? We know it belongs
to
\[
        E_{k,c} = \{y \in [-M,M]^d:y_k \in cH\}.
\]
In the plane for instance, with $H_c = cH \cap [-M,M]$, we have
\[
 E_{1,c} = H_c \times [-M,M],\qquad E_{2,c} = [-M,M] \times H_c,
\]
according to whether we restricted the horizontal or the vertical
coordinate. In general the other $d-1$ coordinates can vary
freely in $[-M,M]$. By Fubini,
\[
  |E_{k,c}| = (2M)^{d-1}|cH \cap [-M,M]|
                           \le (2M)^{d-1}|c||H|.
\]
The choice of $k,c$ depends on $g$, but $H$ and $\Lambda$ are
the same for all $g$. Hence the set
\[
                   E = \bigcup_{k = 1}^d\bigcup_{c \in \Lambda} E_{k,c}
\]
intersects every $g(V)$, since $x_\sigma \in W \subset V$. By
\eqref{eq:Hsize},
\[
   |E| \le d(2M)^{d-1}\left(\sum_{c \in \Lambda}|c|\right)
                     \frac{4\exp(2)|D|}{\log(1+n/2)}.
\]
Neither the number of coordinates nor the set of allowed changes
of scale depends on $n$. Since $D$ is also fixed, we can take
$n$ so large that $|E| < \varepsilon$. By outer regularity take
an open set $G \supset E$ with $|G| < \varepsilon$. As $V$ and
$\varepsilon$ were arbitrary, Lemma~\ref{lem:compact} applied
to the restrictions to $S$ gives a compact null set $C \subset \R^d$
such that $S \cap g^{-1}(C)$ contains a Cantor set for every
$g \in \F$.

We now choose the cube for a given $f\colon U \to \R^d$ as in
the statement.
If $p \in A$ and $Df(p)$ is invertible, by the inverse function
theorem and continuity of $Df$ we can take a closed cube $Q \subset U$ with rational
vertices, $p \in \operatorname{int}Q$ and $\diam Q \le 1$, on which
$f$ is injective and $Df$ is invertible. Thus by compactness
\[
          a_Q:=\min_{x \in Q,\ |e| = 1}|Df(x)e| > 0.
\]
There are uncountably many such $p$ and only countably many such cubes,
so we can take $Q$ with $A \cap \operatorname{int}Q$ uncountable.

Let us write down the bounds we need. Fix $y \in \R^d$ and let
$H_Q$ be an $\alpha$-H\"older constant for $Df$ on this cube.
As in the proof of Theorem~\ref{thm:smooth}, we use a positive
integer $m$ to specify the bounds on the functions and their
derivatives. The dimension remains $d$. Choose
\[
    m \ge \max\{1/a_Q,1/\alpha,H_Q,\|Df\|_{\infty,Q},\|f-y\|_{\infty,Q}\}.
\]
Then $g = (f-y)|_Q$ satisfies, for all $x,z \in Q$ and $|e| = 1$,
\begin{align*}
       |g(x)|&\le m,\qquad 1/m \le |Dg(x)e| \le m,\\
       \|Dg(x)-Dg(z)\|&\le H_Q|x-z|^\alpha \le m|x-z|^{1/m},
\end{align*}
where we used $\diam Q \le 1$. This explains both the choice of
the size of $Q$ and the exponent $1/m$. In particular we do
not have to take a union over all $\alpha$.

For every closed cube $Q$ with rational vertices, $0 < \diam Q \le 1$
and $A \cap \operatorname{int}Q$ uncountable, choose a Cantor set
$S_Q \subset A \cap \operatorname{int}Q$. Again this is possible by
Souslin's perfect set theorem for analytic subsets of $\R^d$
\cite[Theorem~29.1]{Kechris}. For each positive integer $m$, let
$\F_{Q,m}$ consist of all $g \in C^1(Q,\R^d)$ with
\[
 \|g\|_\infty \le m,\quad 1/m \le |Dg(x)e| \le m,\quad
       \|Dg(x)-Dg(z)\| \le m|x-z|^{1/m}
\]
for all $x,z \in Q$ and all unit vectors $e$. Assuming for a moment that this family
is compact, apply the first part of the proof with
$S = S_Q$, $\mu = 1/m$ and $M = m$. Denote the resulting compact null
set in $\R^d$ by $C_{Q,m}$ and put
\[
             B = -\bigcup_{Q,m} C_{Q,m}.
\]
Then $B$ is a null $F_\sigma$ set. For $f,y$ and the corresponding
$Q,m$ chosen above we get a Cantor set
$$T \subset S_Q \cap (f-y)^{-1}(C_{Q,m}).$$
Thus $f|_T$ is injective by the choice of $Q$, and
$y-f(T) \subset -C_{Q,m} \subset B$. Taking $y = 0$ we get
$f(A) \cap (-B) \ne \varnothing$. When $A = K$ is perfect the set of
points of $K$ where $Df$ is invertible is relatively open in $K$,
so it is uncountable as soon as it is nonempty.

Let us finally check the compactness of $\F_{Q,m}$. For a
sequence $(g_j)_j$ in this family the $g_j$'s are $m$-Lipschitz
and the $Dg_j$'s are equicontinuous. As both sequences are
uniformly bounded, by Arzel\`a--Ascoli we can take a subsequence
on which $g_j \to g$ and $Dg_j \to L$ uniformly on $Q$. As in
the proof of Theorem~\ref{thm:smooth} we have to see that
$L = Dg$. For $x,x+h \in Q$ we have
\begin{align*}
 g(x+h)-g(x)
     &=\lim_j\int_0^1Dg_j(x+th)h\,dt
       = \int_0^1 L(x+th)h\,dt,\\
 |g(x+h)-g(x)-L(x)h|
     &\le |h|\int_0^1\|L(x+th)-L(x)\|\,dt
       \le m|h|^{1+1/m},
\end{align*}
since the H\"older bound passes to $L$. This gives $Dg = L$ in
the interior with continuous extension to $Q$. The remaining
inequalities are preserved under uniform limits, hence
$g \in \F_{Q,m}$.
\end{proof}

\section*{Acknowledgements}
I am grateful to Malabika Pramanik for her lecture
\emph{How Small Is Small? Digits, Directions, and Distances},
given at the 2026 CMS Winter Meeting in Montr\'eal, which
inspired this paper.

\section*{AI assistance}
The author used ChatGPT to help organize and revise the exposition,
to check proofs and bibliographic references, and to assist with
calculations and proofs of minor results based on ideas supplied
by the author. The author takes full responsibility for the
mathematical content.

\end{document}